\documentclass[a4paper,12pt,oneside,reqno]{amsart}
\usepackage{hyperref}
\usepackage[headinclude,DIV=13]{typearea}
\areaset{15.1cm}{25.0cm}
\usepackage{amsfonts,amssymb,amsmath,amsthm,bbm, bm}

\usepackage[utf8]{inputenc}
\usepackage[T1]{fontenc}
\usepackage{graphicx, psfrag}

\usepackage{subfigure}
\usepackage{xparse}
\let\realItem\item %
\makeatletter
\NewDocumentCommand\myItem{ o }{%
   \IfNoValueTF{#1}%
      {\realItem}%
      {\realItem[#1]\def\@currentlabel{#1}}%
}
\makeatother

\usepackage{enumitem}    
\setlist[enumerate]{
    before=\let\item\myItem,       %
    label=\textnormal{(\arabic*)}, %
    widest=(2')                    %
}

\newtheorem{theorem}{Theorem}[section]
\newtheorem{lemma}[theorem]{Lemma}
\newtheorem{proposition}[theorem]{Proposition}
\newtheorem{corollary}[theorem]{Corollary}

\newtheorem{assumption}[theorem]{Assumption}

\theoremstyle{remark}
\newtheorem{remark}{Remark}

\def\paragraph#1{\noindent \textbf{#1}}

\numberwithin{equation}{section}

\def\laweq{\overset{\mathrm{law}}=}

\def\Var{\mathop{\rm Var}\nolimits}

\def\eee{\mathrm{e}}
\def\dd{\mathrm{d}}

\def\<{\langle}
\def\>{\rangle}

\def\b{\beta}
\def\e{\epsilon}

\def\g{\gamma}

\def\s{\sigma}
\def\t{\tau}

\def\R{{\mathbb{R} }}  
  
\def\P{{\mathbb{P}}}

\def\C{{\mathbb{C}}} 
\def\E{{\mathbb{E}}}

\let\cal=\mathcal

\def\FF{{\cal F}}

\def\MM{{\cal M}}

\def\XX{{\cal X}}

 \def \b {{\beta}}
 \def \s {{\sigma}}

 \def \t {{\tau}}

 \def \g {{\gamma}}
 
 \def \d {{\delta}}

 \def \ba {\begin{array}}
 \def \ea {\end{array}}

 \def \cF {{\cal F}}

 \newcommand{\be}{\begin{equation}}
 \newcommand{\ee}{\end{equation}}
 \newcommand{\ind}[1]{\mathbbm{1}_{\{#1\}}}

\newcommand{\bea}{\begin{eqnarray}}
 \newcommand{\eea}{\end{eqnarray}}
\def\TH(#1){\label{#1}}\def\thv(#1){\ref{#1}}
\def\Eq(#1){\label{#1}}\def\eqv(#1){(\ref{#1})}

\def\cov{\hbox{\rm Cov}}

 \def \1{\mathbbm{1}}

\DeclareMathOperator{\Ree}{Re}
\DeclareMathOperator{\Imm}{Im}

\def\eee{\hbox{\rm e}}

\usepackage{subfigure,comment,hyperref}
\usepackage{microtype,enumitem}
\usepackage{graphicx} %
\usepackage{color}

\begin{document}

\title[The non-glassy phases of the complex CREM]
{The non-glassy phases of the complex CREM:\\
Beyond weak correlations%
}

\author[M.~Fels]{Maximilian Fels}
\address{M.~Fels\\ Department Mathematik/Informatik\\ Universit\"at zu K\"oln\\
Weyertal 86–90, 50931 K\"oln, Germany}
\email{s6mafels@uni-bonn.de}

\author[L.~Hartung]{Lisa Hartung}
\address{L.~Hartung\\Institut f\"ur Mathematik\\
Johannes Gutenberg-Universit\"at Mainz\\Staudingerweg 9\\ 55099 Mainz, Germany \& RMU Co-Affiliate of Technical University Darmstadt, Germany}
\email{lhartung@uni-mainz.de}

\author[A.~Klimovsky]{Anton Klimovsky}
\address{A.~Klimovsky\\
Institut f\"ur Mathematik\\
Lehrstuhl f\"ur Mathematik VIII -- Angewandte Stochastik\\
Julius-Maximilians-Universit\"at W\"urzburg\\
Emil-Fischer-Str.~30\\
97074 W\"urzburg\\
Germany
}
\email{anton.klimovsky@mathematik.uni-wuerzburg.de}



\begin{abstract}

We study the complex partition function of the continuous random energy model (CREM) on supercritical Galton--Watson trees in the regime of strong correlations, characterized by strict concavity of the covariance profile. We rigorously identify all non-glassy phases of the model and confirm the high-temperature part of the phase diagram conjectured by Kabluchko and Klimovsky (2014). In contrast to the complex random energy model, the strongly correlated CREM exhibits three distinct high-temperature regimes: an expectation-dominated phase, a fluctuation-dominated phase, and a previously unobserved mixed fluctuation--expectation phase.
The latter regime arises from an interior saddle point in the second-moment analysis and reflects a genuinely multiscale interference phenomenon induced by the curvature of the covariance profile. We prove central limit theorems with explicit, phase-dependent normalizations and random variances given by martingale limits. The analysis relies on two main tools of independent interest: a Lindeberg--Feller-type central limit theorem for random recursive structures, and a coupling of CREMs with different covariance profiles that replaces Gaussian comparison arguments unavailable in the complex setting.

\end{abstract}

\thanks{
The work of MF was supported by ISF grants no. 2870/21, 3782/2 and by the Deutsche Forschungsgemeinschaft (DFG) grant DR 1096/2-1.
The work of AK and LH was partly funded by the Deutsche Forschungsgemeinschaft (DFG, German Research
Foundation) through Project-ID 443891315 within SPP 2265 and through Project-ID 412848929. The work of LH was partly funded by the Deutsche Forschungsgemeinschaft (DFG, German Research
Foundation) through Project-ID 390685813 and GZ 2151 - Project-ID 390873048, through Projektnummer 233630050 - TRR 146, and Project-ID 446173099.
}

\maketitle

\section{Introduction}

\subsection{Complex partition functions and hierarchical Gaussian fields}

Complex partition functions of the form
\begin{align}
    \mathcal{X}_{\beta}
    := \sum_{v\in\mathcal{V}} \exp\!\big(\sigma x(v) + i\tau y(v)\big),
    \qquad \beta=\sigma+i\tau\in\C,
\end{align}
where $x$ and $y$ are random fields on configuration space $\mathcal{V}$, play a central role in probabilistic approaches to disordered systems with oscillatory weights.
Such objects arise, for example, in the study of Lee--Yang (or Fisher) zeros, in interference phenomena in random media,
and in probabilistic models for the Riemann zeta function.
From a probabilistic perspective, they are sums of complex exponentials of correlated Gaussian fields,
in which cancellations and correlations interact in a delicate manner.

While the real-valued setting is by now well understood for a wide class of hierarchical and mean-field models,
the complex-temperature case presents fundamental challenges.
In particular, many techniques central to the real regime, most notably Gaussian comparison and positivity-based arguments
are unavailable once oscillatory phases are present.
As a consequence, fluctuation behavior in complex-valued models becomes markedly more sensitive
to the underlying correlation structure.

In this paper, we analyze these phenomena for the continuous random energy model (CREM) on supercritical Galton--Watson trees,
focusing on the strongly correlated regime induced by a strictly concave variance profile.

\subsection{The CREM on a Galton--Watson tree}

The CREM on a continuous-time Galton--Watson tree $\mathbb{T}_t$ with time horizon $t>0$ is a centered Gaussian field $h=(h(v))_{v\in\mathbb{T}_t}$ with hierarchical covariance. Given a nondecreasing profile $A\colon [0,1]\to[0,1]$ with $A(0)=0$ and $A(1)=1$,
\begin{equation}\label{eq:crem-correlation-structure}
    \E[h(v)h(w)]
    = t\,A\!\left(\frac{d(v,w)}{t}\right),
    \qquad v,w\in \mathbb{T}_t,
\end{equation}
where $\mathbb{T}_t$ is the Galton--Watson tree restricted to time horizon $t$ and $d(v,w)$ denotes the overlap of $v$ and $w$. 
This framework interpolates between several classical hierarchical Gaussian models:
the random energy model (REM) corresponds to concentrating all variance at the last scale (a single jump of $A$ at $1$),
standard branching Brownian motion corresponds to the linear profile $A(q)=q$,
and more general profiles $A$ yield variable-speed branching Brownian motions.

We focus on the strongly correlated regime, characterized by strict concavity of $A$
(equivalently, a strictly decreasing local variance rate $A'$).
In this setting, early increments exert a lasting influence on the field and the correlation structure is genuinely inhomogeneous across scales;
this lack of scale homogeneity is the key source of the new phenomena identified in this work.

We restrict ourselves to Galton--Watson trees with branching rate $1$ whose offspring distribution $(p_k)_{k\ge 0}$
 has mean $\sum_{k\ge 0} k p_k = 2$, finite second factorial moment
$K:=\sum_{k\ge 0} k(k-1)p_k<\infty$, and $\sum_{k \ge 0} k^{2+\eta_0}p_k<\infty$ for some $\eta_0 > 0$.
\begin{figure}
    \centering
    \includegraphics[width=12cm]{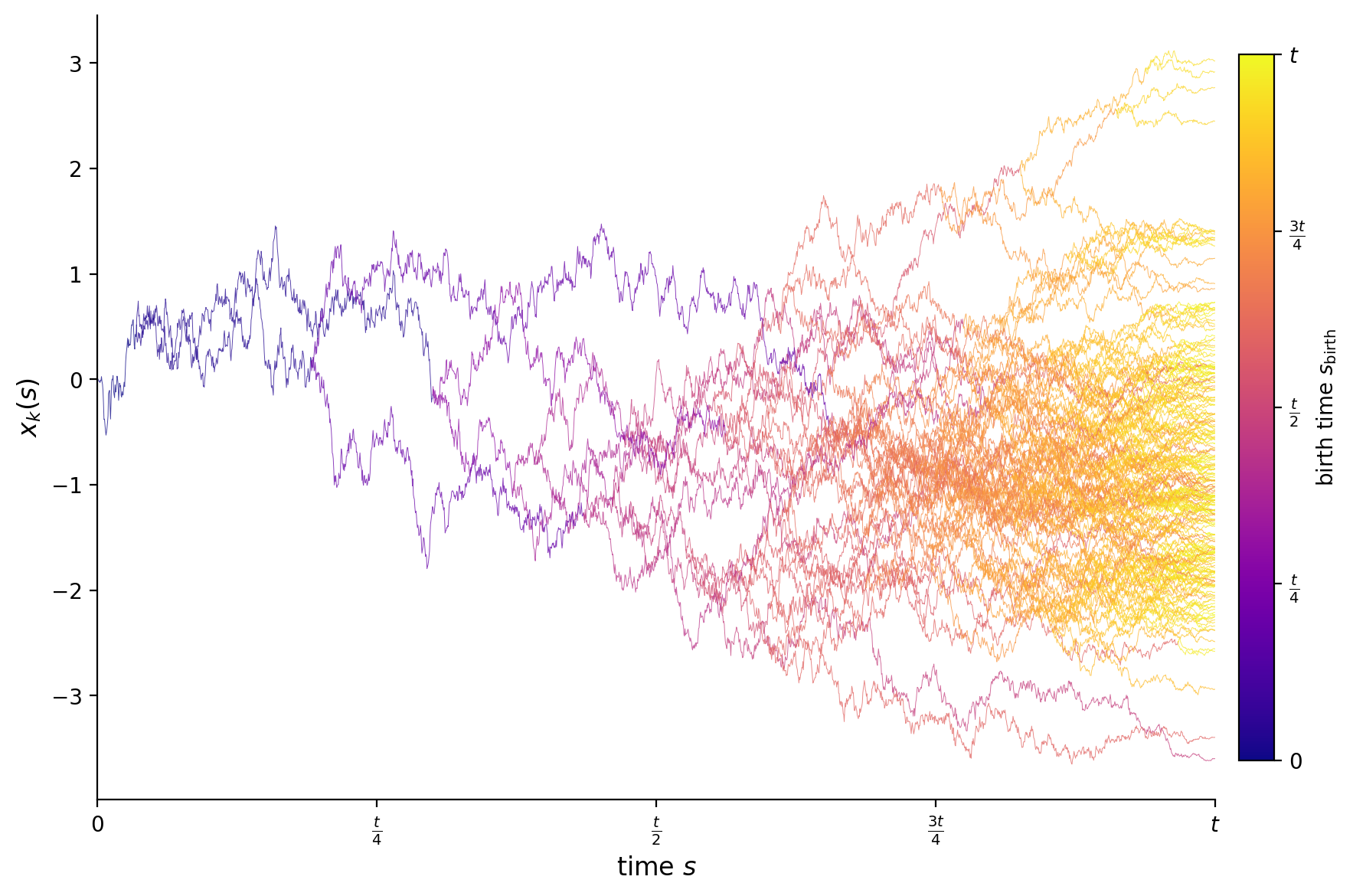}
    \caption{A simulated realization of the CREM for $A(q) := 2q - q^2$. Simulation of a binary Galton–Watson BBM with branching rate 1, time horizon $t = \log 256 \approx 5.55$. In this realization, $n(t) = 251$.
    Note the decreasing speed of diffusion over time.}
    \label{fig:crem}
\end{figure}
For a given time $t \geq 0$,  we consider the configuration space $\mathcal{V} = \mathcal{V}_t := \{i_1(t),\dots$, $i_{n(t)}(t)\}$, where $i_k(t)$ labels the $k$-th particle in the Galton--Watson tree at time $t$
and $n(t)$ is the number of particles alive at time $t$ (so $\E[n(t)]=\eee^t$ under the above normalization).\footnote{i.e., the  configuration space at time $t$ is the boundary of the tree $\mathbb{T}_t$}
For $s\le t$ and $1\le k\le n(t)$, we write $i_k(s,t)$ for the unique ancestor at time $s$ of particle $i_k(t)$;
there may be several indices $k\ne l$ such that $i_k(s,t)=i_l(s,t)$.
The collection of all ancestors induces the random tree
\begin{equation}\label{eq:gw-tree}
\mathbb{T}_t := \{ i_k(s,t) : 0 \le s \le t,\ 1\le k \le n(t) \},
\end{equation}
and we denote by $\mathcal{F}^{\mathbb{T}_t}$ the $\sigma$-algebra generated by the tree up to time $t$.
To lighten notation, we write $x_k(s)$ for the field value at time $s\in[0,t]$ along the ancestral line of particle $i_k(t)$.

Fix $\rho\in[-1,1]$.
We consider a pair of CREMs $(x,y)$ on the same underlying tree such that, for all $v,w\in\mathbb{T}_t$,
\begin{equation}\label{eq:rho}
    \cov\!\big(x(v),y(w)\big)
    = \rho\, t\,A\!\left(\frac{d(v,w)}{t}\right).
\end{equation}
Equivalently,
\begin{equation}\label{rem:decomposition-dependent-and-independent-components}
    y=\rho x+\sqrt{1-\rho^2}\,z,
\end{equation}
where $z$ is a CREM on the same tree, independent of $x$.
To simplify notation, we occasionally suppress the dependence of quantities on $\rho$ when clear from context.

We define the \textit{partition function} of the complex CREM at inverse temperature $\beta=\sigma+i\tau\in\C$ by
\begin{equation}\label{eq:real.1}
\mathcal{X}_{\beta,\rho}(t)
:= \sum_{k=1}^{n(t)} \exp\!\big(\sigma x_k(t)+i\tau y_k(t)\big).
\end{equation}
The parameter $\rho$ quantifies the correlation between the real and imaginary components; in particular, $\rho=1$ reduces to the real CREM at complex temperature $\beta$.

When $A$ concentrates all variance at the final scale (a single jump at $1$), the model reduces to the REM and the behavior of~\eqref{eq:real.1} was analyzed in~\cite{KaKli14}.
Step-function profiles $A$ (GREM-type models) were examined in~\cite{KaKli14_G}.
Standard branching Brownian motion, corresponding to $A(q)=q$, was considered in~\cite{HK15,hartklim18}. The case when $A(x)<x$ for $x\in (0,1)$ was treated in \cite{fels2023phase}.
In this paper, we focus on strictly concave profiles $A$ and analyze the high-temperature phases, validating a conjecture from~\cite{KaKli14_G} and exhibiting a new mixed fluctuation--expectation (FE) phase.

\subsection{Phase structure}

For the complex random energy model (REM), the non-glassy (high-temperature) regime splits into an expectation-dominated phase and a fluctuation-dominated (CLT) phase, separated by a sharp boundary. In contrast, for the strongly correlated CREM the high-temperature region exhibits an additional mixed regime.%
\footnote{Throughout, we work with a supercritical continuous-time Galton--Watson tree with $p_0=0$.}

Based on earlier conjectures \cite{KaKli14_G}, one expects several phases whose characteristics depend on the interplay between temperature and correlations. The present work gives a complete and rigorous description of all non-glassy phases and reveals a regime that is absent in the REM and in (homogeneous) branching Brownian motion, and more generally for weak profiles satisfying $A(q)\le q$ for all $q\in[0,1]$, cf., \cite{fels2023phase}.

Specifically, besides the expectation-dominated phase and the fluctuation-dominated phase, we identify a mixed fluctuation--expectation phase (FE). In this regime the partition function satisfies a CLT, but the correct normalization combines an expectation-type contribution from late genealogical times with a fluctuation-type contribution coming from early times. The emergence of FE is a direct consequence of the curvature of the variance profile and reflects a genuinely multiscale interference mechanism.

The FE phase originates from the second-moment (many-to-two) analysis of the partition function. Under strict concavity of $A$, the off-diagonal contribution develops an interior Laplace saddle at a profile-dependent relative time. Contributions from genealogical times before and after this saddle must be balanced simultaneously, producing a normalization that is neither purely expectation-driven nor purely fluctuation-driven. This mechanism does not rely on scale invariance (logarithmic correlations) and therefore extends well beyond the classical log-correlated universality class.

\begin{figure}[htbp]
\begin{minipage}[b]{0.59\textwidth}
\centering
\includegraphics[width=\textwidth]{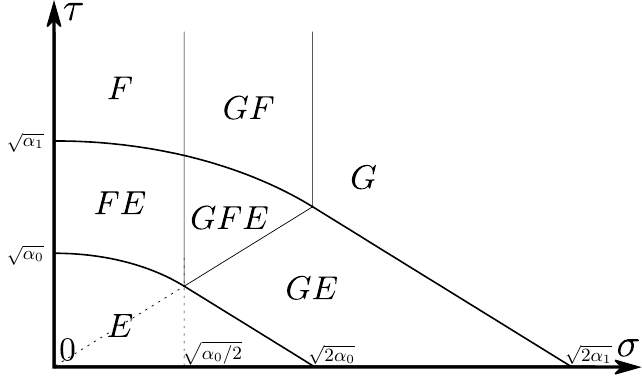}
\end{minipage}
\hfill
\caption{\small
Conjectured phase diagram of the complex CREM in the strong correlation regime (from \cite{KaKli14_G}). This paper confirms the existence and characteristics of the high-temperature phases E, FE, and F.}
\vfill
\label{fig-rem-phase-diagram-strong-cor}
\end{figure}

The phase diagram was conjectured in \cite[Section~2.10]{KaKli14_G}. For strictly concave functions $A$, seven phases emerge in total, as illustrated in Figure~\ref{fig-rem-phase-diagram-strong-cor}. The present work confirms the conjectured structure in the non-glassy region (Phases E, FE, and F). The remaining phases (GF, G, GE, and GFE), in which the partition function is governed by extremes of variable-speed branching Brownian motion, are not addressed here. These phases require different techniques as a CLT no longer holds.

We now specify the three high-temperature phases (subsets of the complex inverse temperature plane $\beta=\sigma+i\tau$) which emerge in the complex CREM in the strong correlation regime, cf.~Figure~\ref{fig-rem-phase-diagram-strong-cor}.
\begin{align}
\label{eq:phases}
E
& :=
\Bigl\{\beta = \sigma+i\tau\in\C:\; (\sigma^2+\tau^2<\alpha_0)\lor \big(|\sigma|+|\tau|<\sqrt{2\alpha_0},\ |\sigma|\ge \sqrt{\alpha_0/2}\big)\Bigr\},
\nonumber
\\
FE
& :=
\Bigl\{\beta=\sigma+i\tau\in\C:\; 0<\gamma(\beta)<1,\; |\sigma|<\sqrt{\alpha_0/2}\Bigr\},
\nonumber
\\
F
& :=
\Bigl\{\beta=\sigma+i\tau\in\C:\ |\beta|^2>\alpha_1,\; |\sigma|<\sqrt{\alpha_0/2}\Bigr\},
\nonumber
\\
\partial_{F,FE}
& :=
\Bigl\{\beta=\sigma+i\tau\in\C:\;|\beta|^2=\alpha_1,\; |\sigma|<\sqrt{\alpha_0/2}\Bigr\},
\end{align}
where
\begin{itemize}
    \item \textbf{[The initial and the terminal critical inverse temperature factors]}
    \begin{align}
        \label{eq:alpha0}
        \alpha_0 := (A'(0))^{-1}, \quad \alpha_1 := (A'(1))^{-1},
    \end{align}
    with the convention $\alpha_1:=\infty$ if $A'(1)=0$; in that case $F=\partial_{F,FE}=\emptyset$ (as for $A(q)=2q-q^2$ in Figure~\ref{fig:crem}).
    \item \textbf{[The relative fluctuation--expectation switching time]}
    \begin{align}
        \label{eq:gamma}
        \gamma(\beta)
        := \sup\Bigl\{0\le q\le 1:\ \sigma^2+\tau^2\ge (A'(q))^{-1}\Bigr\},
        \qquad \beta=\sigma+i\tau, \qquad \text{with } \sup\emptyset:=0.
    \end{align}
\end{itemize}
Under strict concavity, $A'$ is strictly decreasing; in particular $0<\gamma(\beta)<1$ is equivalent to the balance condition
$(\sigma^2+\tau^2)A'(\gamma(\beta))=1$.

The phase interpretation is as follows:
\begin{itemize}

    \item \textbf{[E(xpectation) phase]}
    As $t\to\infty$, the partition function $\XX_{\beta,\rho}(t)$ is expectation-driven: after rescaling by its mean,
    $\E[\XX_{\beta,\rho}(t)]$, it converges to a non-degenerate random limit and no additional fluctuation scale emerges.
    See Theorem~\ref{phaseB1}.

    \item \textbf{[F(luctuation) phase]}
    In this regime, $\XX_{\beta,\rho}(t)$ satisfies a (conditional) central limit theorem with random variance.
    The mean is negligible compared to fluctuations, and the correct normalization is of (conditional) standard-deviation order (variance-driven scaling).
    See Theorem~\ref{clt.B4}.

    \item \textbf{[FE (fluctuation--expectation) phase]}
    In the FE phase, $\XX_{\beta,\rho}(t)$ exhibits (conditionally) Gaussian fluctuations with a \emph{random} limiting variance reflecting early-time randomness that is propagated through the hierarchy.
    There exists a switching time $t\,\gamma(\beta)$ such that the early segment $s\in[0,t\,\gamma(\beta)]$ contributes through its \emph{fluctuations} (variance-dominated), while the late segment $s\in[t\,\gamma(\beta),t]$ contributes predominantly through its \emph{mean} (expectation-dominated).
    See Theorem~\ref{clt.B3}.

\end{itemize}

\begin{assumption}[Strict concavity of the variance profile] \label{weak}
Let $A\colon [0,1]\to[0,1]$ be right-continuous and non-decreasing, with $A(0)=0$ and $A(1)=1$.
Assume in addition that $A\in C^2([0,1])$ is strictly concave, i.e.\ $A'$ is strictly decreasing. In particular, $A'>0$ on $[0,1)$; the case $A'(1)=0$ is allowed (then $\alpha_1=\infty$, see \eqref{eq:alpha0}).
\end{assumption}

\begin{assumption}[Non-degenerate switching time]\label{nondeg}
For the given $\beta$, the switching time $\gamma=\gamma(\beta)$ from \eqref{eq:gamma} satisfies $A''(\gamma)<0$.
\end{assumption}

\begin{remark}
Assumption~\ref{nondeg} is needed only in Phase~FE and on $\partial_{F,FE}$, where $\gamma=1$ and it reads $A''(1)<0$. It holds for every $\beta$ if $A''<0$ on $[0,1]$, e.g.\ for $A(q)=2q-q^2$ in Figure~\ref{fig:crem}. Under Assumption~\ref{weak} alone, $A''\le 0$ and $A''$ cannot vanish on an interval, so Assumption~\ref{nondeg} can fail only if $|\beta|^2$ lies in the closed set $\{1/A'(q):\,A''(q)=0\}$, which has empty interior: it is the image of the closed set $\{A''=0\}\cap[0,1)$, which contains no interval, under the continuous, strictly increasing map $q\mapsto 1/A'(q)$; the preimage of an interval would be an interval. At such $\beta$ the saddle point is degenerate and the normalization $t^{1/4}$ in Theorem~\ref{clt.B3} changes.
\end{remark}

\subsection{Main results}

We characterize the limiting behavior of the complex partition function
$\mathcal X_{\beta,\rho}(t)$ in all non-glassy (high-temperature) phases of the strongly correlated CREM.
Phase~E is expectation-driven and yields a (complex) branching martingale limit.
Phase~F is fluctuation-driven and yields a central limit theorem with random variance.
Phase~FE is a genuinely mixed regime: a CLT holds, but the correct normalization combines
expectation-scale and fluctuation-scale factors and includes an additional factor $t^{1/4}$,
reflecting an interior Laplace saddle in the second-moment analysis.

\smallskip
\noindent\textbf{Results at a glance.}
Let $\beta=\sigma+i\tau\in\C$ and $t\to\infty$.
\begin{itemize}
\item \textbf{Phase E:} after normalization by the mean, $\mathcal X_{\beta,\rho}(t)$ converges in probability
to a non-degenerate complex branching martingale limit (Theorem~\ref{phaseB1}).
\item \textbf{Phase FE:} $\mathcal X_{\beta,\rho}(t)$ satisfies a CLT with mixed normalization
(in particular a $t^{1/4}$ factor) and random limiting variance (Theorem~\ref{clt.B3}).
\item \textbf{Phase F:} $\mathcal X_{\beta,\rho}(t)$ satisfies a CLT on (conditional) standard-deviation scale
with random limiting variance (Theorem~\ref{clt.B4}).
\end{itemize}

Two tools drive the proofs which are of independent interest.
First, we establish a Lindeberg--Feller-type CLT for random recursive (branching) decompositions.
Second, we construct a strong pathwise coupling between CREMs with different variance profiles,
which replaces Gaussian comparison arguments that are unavailable in the complex setting.

\paragraph{A reference BBM martingale.}
For the random variances appearing in the CLTs, we recall the complex additive martingale associated with
(appropriately rescaled) branching Brownian motion (i.e.\ the CREM with linear profile $A(q)=q$):
\begin{equation}\Eq(mart.1)
\MM_{\sigma,\tau}(t)
:=
\sum_{k=1}^{n(t)}
\exp\!\Big\{-t\Big(1+i\rho\sigma\tau+\frac{\sigma^2-\tau^2}{2}\Big)\Big\}
\exp\!\big\{\sigma \tilde x_k(t)+i\tau \tilde y_k(t)\big\},
\end{equation}
where $\{\tilde x_k(t)\}_{k\le n(t)}$ and $\{\tilde y_k(t)\}_{k\le n(t)}$ are correlated standard BBMs
on the same underlying Galton--Watson tree (cf.\ \eqref{eq:rho}).
It is known (see \cite{hartklim18}) that in the parameter regime of uniform integrability the martingale
$\MM_{\sigma,\tau}(t)$ converges almost surely and in $L^1$ to a non-degenerate limit $\MM_{\sigma,\tau}$.

To express the initial slope of the CREM profile, we set
\begin{align}\label{eq:initial-speed-factor}
A'(0)=:a_b^2,
\qquad \text{so } a_b=\sqrt{A'(0)}.
\end{align}

\begin{remark}[Coupled martingale limits and the hat notation]\label{rem:hatM}
In the CLT statements the limiting variance involves $\widehat{\mathcal M}_{2\sigma a_b,0}$
rather than $\mathcal M_{2\sigma a_b,0}$.
The hat indicates that we use a \emph{specific coupled realization} of the BBM martingale limit on the \emph{same}
underlying Galton--Watson tree as the CREM.
More precisely, by the CREM--CREM coupling (Theorem~\ref{thm.comp}) we construct on the original probability space
a linear-profile reference CREM $(\widetilde X,\widetilde Y)$ with $\widetilde A(q)=a_b^2 q$
driven by the same branching Brownian motions.
Defining the associated BBM martingale $\widetilde{\mathcal M}_{\sigma,\tau}(t)$ as in \eqref{mart.1} with $(\tilde x,\tilde y)=a_b^{-1}(\widetilde X,\widetilde Y)$,
we set
\[
\widehat{\mathcal M}_{\sigma,\tau}:=\lim_{t\to\infty}\widetilde{\mathcal M}_{\sigma,\tau}(t).
\]
Then $\widehat{\mathcal M}_{\sigma,\tau}$ has the same law as the standard BBM limit $\mathcal M_{\sigma,\tau}$,
but is now a measurable functional of the original CREM randomness (tree and driving Brownian motions).
This is the random variance appearing in our CLTs.
\end{remark}

\paragraph{Notation.}
We write $\Longrightarrow$ for convergence in distribution.
For $s^2>0$, let $\mathcal N_{\C}(0,s^2)$ denote the centered complex isotropic Gaussian law with density
\[
z \longmapsto \frac{1}{\pi s^2}\exp\!\Big(-\frac{|z|^2}{s^2}\Big)
\qquad (z\in\C)
\]
with respect to Lebesgue measure on $\C$.

\smallskip
We now state the main results for the partition function in phases F, FE (and on $\partial_{F,FE}$), and E.
Recall $K=\sum_{k=1}^{\infty}k(k-1)p_k$ (with $p_0=0$).

\begin{theorem}[CLT with random variance in Phase F]\TH(clt.B4)
Let $A$ satisfy Assumption~\ref{weak}. Let $\beta=\sigma+i\tau\in F$ and $\rho\in[-1,1]$. Then,
\begin{equation}\Eq(clt.1.1.F)
\frac{\XX_{\beta,\rho}(t)}{\exp\{t(\tfrac12+\sigma^2)\}}
\underset{t\to\infty}{\Longrightarrow}
\mathcal N_{\C}\!\left(0,\ \Big(1+\frac{K}{(\sigma^2+\tau^2)A'(1)-1}\Big)\widehat{\MM}_{2\sigma a_b,0}\right).
\end{equation}
\end{theorem}

\begin{remark}[Variance-mixture interpretation and mode of convergence]
In Theorems~\ref{clt.B4} and \ref{clt.B3}, the notation $\Longrightarrow \mathcal N_{\C}(0,V)$ denotes convergence
to a variance-mixture of complex Gaussians: the limit can be realized as $Z\sqrt{V}$, where $Z\sim\mathcal N_{\C}(0,1)$
is independent of the branching $\sigma$-algebra and $V$ is the stated random variance on the original probability space.
We only claim convergence in distribution here and do not pursue stable convergence.
\end{remark}

\begin{theorem}[CLT with random variance in Phases FE and on the boundary $\partial_{F,FE}$]\TH(clt.B3)
Let $A$ satisfy Assumption~\ref{weak}. Let $\beta=\sigma+i\tau\in FE\cup\partial_{F,FE}$ satisfy Assumption~\ref{nondeg}, and let $\rho\in[-1,1]$.
Recall \eqref{eq:gamma} and write $\gamma=\gamma(\beta)$. Then,
\begin{multline}\Eq(clt.1.1)
\frac{\XX_{\beta,\rho}(t)}{t^{1/4}\exp\!\Big\{\frac{\gamma}{2}t+\sigma^2 A(\gamma)t+(1-\gamma)t+\tfrac{1}{2}(\sigma^2-\tau^2)(1-A(\gamma))t\Big\}}
\\
\underset{t\to\infty}{\Longrightarrow}
\begin{cases}
\mathcal N_{\C}\!\Big(0,\ K\Big(\dfrac{2\pi A'(\gamma)}{|A''(\gamma)|}\Big)^{1/2}\widehat{\MM}_{2\sigma a_b,0}\Big),
& \beta\in FE,\\[0.6em]
\mathcal N_{\C}\!\Big(0,\ \dfrac{K}{2}\Big(\dfrac{2\pi A'(1)}{|A''(1)|}\Big)^{1/2}\widehat{\MM}_{2\sigma a_b,0}\Big),
& \beta\in \partial_{F,FE}.
\end{cases}
\end{multline}
\end{theorem}

\begin{remark}
A CLT similar to \eqref{clt.1.1} holds also for $\beta\in E$, as long as $|\sigma|<\sqrt{\alpha_0/2}$,
with $\alpha_0$ as in \eqref{eq:alpha0}; see Theorem~\ref{thm:CLT-E-epsilon}.
As for the proofs of Theorem~\ref{clt.B4} and Theorem~\ref{clt.B3}, we verify a Lindeberg--Feller condition.
Alternatively, one could use the method of moments, as in \cite[Theorem~1.11]{hartklim18}.
\end{remark}

\begin{theorem}[Fluctuations in Phase E]\label{phaseB1}
Let $A$ satisfy Assumption~\ref{weak}. Let $\beta=\sigma+i\tau\in E$ and $\rho\in[-1,1]$.
Then there exists a coupled realization $\widehat{\mathcal{M}}_{a_b\sigma,a_b\tau}$ of $\mathcal{M}_{a_b\sigma,a_b\tau}$
on the same underlying Galton--Watson tree as $x$ and $y$ such that
\[
\exp\!\Big\{-t\Big(1+i\rho\sigma\tau+\frac{\sigma^2-\tau^2}{2}\Big)\Big\}\,\XX_{\beta,\rho}(t)
\ \xrightarrow[t\to\infty]{\ \P\ }\ \widehat{\mathcal{M}}_{a_b\sigma,a_b\tau}.
\]
\end{theorem}

\begin{remark}[Regime of weak correlations, expectation phase]
The proof of Theorem~\ref{phaseB1} also applies in the \textbf{regime of weak correlations},
where the concavity assumption on $A\in C^2([0,1])$ is replaced by $A(q)\le q$ for all $q\in[0,1]$, provided that $A'(0)>0$:
in the proof of Proposition~\ref{Prop.B1.1}, one uses $tA(s/t)\le s$ and $A'\le\|A'\|_\infty$ instead of \eqref{eq:Lp-V}.
In that case the high-temperature phase $E$ coincides with the one found for the REM:
\begin{align}
\beta \in \{ \beta \in \C : \sigma^2 + \tau^2 < 1 \}
\ \cup\
\{\beta \in \C : |\sigma|+|\tau| < \sqrt{2},\ |\sigma| \geq \sqrt{2}/2 \}.
\end{align}
Compare \cite{fels2023phase}.
\end{remark}

\paragraph{Mechanism behind the FE phase.}
The mixed fluctuation--expectation (FE) phase is driven by an \emph{interior} Laplace saddle in the off-diagonal
(many-to-two) contribution to the second moment.
This phenomenon is specific to the strongly correlated regime, i.e.\ to strictly concave variance profiles $A$.

More precisely, after the many-to-two reduction and the macroscopic time-splitting $q=s/t$,
the relevant exponent can be written as
\begin{align}\label{eq:FE-exponent}
g_\beta(q)
:=
-q+\gamma+(\sigma^2+\tau^2)\bigl(A(q)-A(\gamma)\bigr),
\qquad q\in[\varepsilon,1],
\end{align}
where $\beta=\sigma+i\tau$ and $\gamma=\gamma(\beta)\in(0,1)$ is the switching time defined by
\begin{align}\label{eq:FE-balance}
(\sigma^2+\tau^2)A'(\gamma)=1,
\,
\text{equivalently}\,\,
\gamma(\beta)
=
\sup\Bigl\{q\in[0,1]: \sigma^2+\tau^2\ge (A'(q))^{-1}\Bigr\}.
\end{align}
Since $A$ is strictly concave, $A'$ is strictly decreasing, and therefore
\begin{align}\label{eq:FE-derivative}
g_\beta'(q)=-1+(\sigma^2+\tau^2)A'(q)
\end{align}
vanishes only at $q=\gamma$.
Moreover,
\begin{align}\label{eq:FE-saddle}
g_\beta(\gamma)=0,
\qquad
g_\beta''(\gamma)=(\sigma^2+\tau^2)A''(\gamma)<0 \quad\text{(Assumption~\ref{nondeg})},
\end{align}
so $q=\gamma$ is the unique global maximizer of $g_\beta$ on $[\varepsilon,1]$.

Consequently, the off-diagonal integral is asymptotically governed by a Gaussian neighborhood of width $t^{-1/2}$
around $q=\gamma$, and Laplace's method yields a contribution of order $t^{-1/2}$.
In the FE regime this factor is exactly compensated by the phase-dependent normalization,
which explains the characteristic additional factor $t^{1/4}$ in the CLT scale.
The resulting normalization is genuinely mixed: it combines expectation-type factors from the late-time segment
$[t\gamma,t]$ with fluctuation-type factors from the early-time segment $[0,t\gamma]$.

At the probabilistic level, this corresponds to a two-stage decomposition of the partition function.
Up to time $t\gamma$, the contributions are fluctuation-dominated and encode a martingale limit
(via the BBM/CREM coupling at initial slope $A'(0)$);
on the remaining interval $[t\gamma,t]$, the contributions remain expectation-dominated.
This mechanism explains both the appearance of a distinct FE phase in the strongly correlated setting
and the random variance in the limiting complex Gaussian law.

\subsection{Motivation and related literature.} 
In the physics literature, Derrida pioneered the study of random energy models (REM) as toy models for mean-field disordered systems and, in particular, those at complex temperatures or even complex energies/potentials \cite{Derrida_zeros, cook1990lyapunov, DerridaEvansSpeer1993, Takahashi2011}. Rigorous analysis of REM, GREM, branching Brownian motion, and random polymer models with complex random energies has been extensively developed in recent years \cite{MRRV_glassyphase, KaKli14, KaKli14_G, HK15, hartklim18, MedinaFlores2023directed}. A natural analogue in the context of log-correlated Gaussian fields is the so-called Gaussian multiplicative chaos. Complex temperatures in this setting have recently been treated in several works \cite{LRV15, HairerShen2016, NewmanWu2019, JunnilaSaksmanWebb2020, Lacoin2023convergence}, while the emerging field of holomorphic multiplicative chaos has gained significant traction as a holomorphic analogue of Gaussian multiplicative chaos, particularly in connection with random matrix theory and the characteristic polynomials of large unitary ensembles \cite{holomorphic_chaos_fourier_2024}.

The motivation for studying complex partition functions is manifold. The classical Lee-Yang theory of phase transitions \cite{LY52, bena2005statistical} provides perhaps the most fundamental framework: phase transitions are characterized by the occurrence of real accumulation points of complex zeros of partition functions (sums of random exponentials). In this theory, the free energy is analytic on the real axis in finite systems but develops singularities in the thermodynamic limit precisely when Lee-Yang zeros approach the real axis \cite{lee_yang_formalism_2024, yang_lee_quantum_2025}. Recent experimental advances have made direct observation of Lee-Yang zeros possible \cite{yang_lee_experimental_2024}, while theoretical extensions now encompass quantum phase transitions \cite{yang_lee_quantum_2025, yang_lee_nonequilibrium_2000} and nonequilibrium dynamics.

Beyond phase transitions, complex partition functions arise naturally in interference modeling. Quantum interference effects, fundamental to quantum computing and quantum walks, manifest as cancellation phenomena in sums or integrals of complex exponentials with random phases \cite{quantum_interference_2019, quantum_walks_2024}. This leads to characteristic amplitude distributions that differ markedly from their classical counterparts, exhibiting both constructive and destructive interference patterns that are central to quantum algorithms and quantum information processing.

The connections to quantum physics extend further through quantum spin glass models, where the interplay between disorder, quantum fluctuations, and complex energies generates rich phase diagrams. The quantum random energy model (QREM) \cite{quantum_rem_spectral_2022} exemplifies this, exhibiting localization-delocalization transitions governed by complex spectral properties that parallel the classical REM but with quantum coherence effects. Somewhat similar effects are also present in quantum spin glass models \cite{ManaiWarzel2022GREM, AdhikariBrennecke2020QuantumSK}.

Perhaps most remarkably, there exist deep connections between random energy models and the Riemann $\zeta$-function \cite{Bailey_2022, Knauf1999-vq}. The statistical mechanics of random energy landscapes, random matrix theory, and number theory intersect through several pathways. The Montgomery--Odlyzko law, which is conjectural but strongly supported by numerical evidence, states that the distribution of spacings between successive non-trivial $\zeta$-function zeros is statistically identical to eigenvalue spacings in Gaussian unitary ensembles \cite{keating_quantum_chaos}. More recently, freezing transition scenarios from random energy models have been conjectured to determine value distributions of maxima of characteristic polynomials of large random unitary matrices \cite{freezing_transition_2012}, with compelling evidence that these results extend to extreme values of the Riemann $\zeta$-function along the critical line. These connections suggest profound underlying structures linking prime number theory, statistical mechanics, and random matrix universality.

The connection between the location of Fisher zeros and deterministic approximation algorithms for the partition function was developed in \cite{bencs2026zeros}.

A crucial common thread throughout all these applications is the study of functionals of \textit{sums of complex random exponentials}. Whether in Lee-Yang theory, quantum interference, or $\zeta$-function connections, the mathematical core involves understanding how complex exponentials with random coefficients combine to produce macroscopic phenomena ranging from phase transitions to quantum computational speedups to number-theoretic phenomena.

\paragraph{Outline of the article.}
Section~\ref{sec:clt} states and proves a Lindeberg--Feller-type central limit theorem for random recursive structures. Section~\ref{sec:coupling} establishes a CREM--CREM coupling that replaces Gaussian comparison arguments in the complex setting. In Section~\ref{sec:f-fe}, the Lindeberg--Feller theorem is applied to the complex CREM partition function in Phases~F, FE, and~E, establishing Theorems~\ref{clt.B4}, \ref{clt.B3}, and~\ref{thm:CLT-E-epsilon}. Section~\ref{sec:phase-e} analyzes the partition function in Phase~E and proves Theorem~\ref{phaseB1}.

\section{A Lindeberg-Feller CLT for random recursive structures}
\label{sec:clt}
In this section, we state and prove a central-limit-type theorem for random recursive structures. This theorem is used in Section \ref{sec:f-fe} to prove Theorem \ref{clt.B4} and \ref{clt.B3}.

\begin{theorem}[Lindeberg-Feller CLT for random recursive structures]\label{Thm.Lindeberg2}
Let $f\colon \mathbb{R}_+\to \mathbb{R}_+$ be such that $f(t) \to \infty$ and $t-f(t) \to \infty$ as $t \to \infty$, and let $n_t := n(f(t))$ be an $\mathbb{N}$-valued, $\mathcal{F}_{f(t)}$-measurable random variable. To streamline the notation, we define for each $i \in [m]$ and $k \geq 1$:
\begin{equation}
    a_{i,k} := a^{(i)}_k(f(t)), \qquad X_{i,k} := S^{(i)}_k(t-f(t)), \qquad \hat{X}_{i,k} := X_{i,k} - \E[X_{i,k}].
\end{equation}
Assume that for all $i \in [m]$, the sequence $\{a_{i,k}\}_{k}$ is $\mathcal{F}_{f(t)}$-measurable, and that the random vectors $(X_{i,k})_{i\in[m]}$, $k\geq1$, are i.i.d., square-integrable and independent of $\mathcal{F}_{f(t)}$. 

Let the process $S(t)$ be defined as
\begin{equation}
    S(t) = \sum_{i=1}^m \sum_{k=1}^{n_t} a_{i,k} X_{i,k}.
\end{equation}
Furthermore, assume the following hold as $t \to \infty$:
\begin{description}[font=\normalfont\textbf, labelindent=0.5cm, leftmargin=2cm, style=multiline]
    \item[(Cov)] $\cov[X_{i,1}, X_{j,1}] \to C_{ij}$ for all $i,j \in [m]$.
    
    \item[(Dist)] $\bigl(\sum_{k=1}^{n_t} a_{i,k} a_{j,k}\bigr)_{i,j\in[m]} \Rightarrow (Z_{ij})_{i,j\in[m]}$ jointly in distribution, and, for all $i \in [m]$, $\limsup_{t\to\infty}\E\bigl[\sum_{k=1}^{n_t} a_{i,k}^2\bigr]<\infty$.
    
    \item[(Mean)] $\sum_{i=1}^m \bigl|\E[X_{i,1}]\bigr|\, \E\Bigl[\sum_{k=1}^{n_t}|a_{i,k}|\Bigr] \to 0$.
    
    \item[(Lind)] \emph{(Lindeberg condition)} For all $\e>0$,
    \begin{equation*}
        \E\Biggl[\sum_{k=1}^{n_t}\Big|\sum_{i=1}^{m} a_{i,k} \hat{X}_{i,k}\Big|^2 \ind{|\sum_{i=1}^{m} a_{i,k} \hat{X}_{i,k}| \geq \e}\Biggr] \to 0.
    \end{equation*}
\end{description}
Then, as $t \to \infty$,
\begin{equation}
    S(t) \Longrightarrow \mathcal{N}\Bigl(0,\sum_{i,j=1}^m C_{ij}Z_{ij}\Bigr),
\end{equation}
i.e.\ the limit is a centered Gaussian variance mixture with random variance $\sum_{i,j=1}^m C_{ij}Z_{ij}$.
\end{theorem}
\begin{proof}
Let $\hat{S}(t)$ be the centered sum:
\begin{equation}
    \hat{S}(t) = \sum_{i=1}^m \sum_{k=1}^{n_t} a_{i,k} \hat{X}_{i,k}.
\end{equation}
Note that $\E[\hat{S}(t)]=0$, even when only averaging over the $X_{i,k}$ variables.
By Markov's inequality,
\begin{align}
    \P\Biggl\{\Big|\sum_{i=1}^m \E[X_{i,1}] \sum_{k=1}^{n_t} a_{i,k} \Big| > \d \Biggr\} \leq \d^{-1} \sum_{i=1}^m \bigl|\E[X_{i,1}]\bigr|\, \E\Big[\sum_{k=1}^{n_t} |a_{i,k}| \Big],
\end{align}
which converges to zero as $t\to\infty$ by Assumption \textbf{(Mean)}.
Hence, it suffices to prove that $\hat{S}(t)$ converges to the desired limit.

To show this, we adapt the steps of the standard proof of the Lindeberg-Feller CLT via characteristic functions. Let $s\in \R$. We have
\begin{equation}\label{eq:3.3}
    \E\left[\mathrm{e}^{is\hat{S}(t)}\right] = \E\Biggl[ \prod_{k=1}^{n_t} \E\Biggl[ \mathrm{e}^{is\sum_{i=1}^m a_{i,k} \hat{X}_{i,k}} \bigg\vert \mathcal{F}_{f(t)} \Biggr] \Biggr].
\end{equation}

Write $\xi_{k}:=\sum_{i=1}^m a_{i,k} \hat{X}_{i,k}$ and
\begin{equation}\label{eq:5.26}
    v_{k}:=\E\bigl[\xi_k^2\,\big|\,\mathcal{F}_{f(t)}\bigr]=\sum_{i,j=1}^m a_{i,k} a_{j,k} \cov[X_{i,1}, X_{j,1}].
\end{equation}
For $x\in\R$, we write $\mathrm{e}^{ix} = 1 + ix - \frac{x^2}{2} + R_x$, where the remainder satisfies $|R_x| \leq \min\bigl(\frac{|x|^3}{6}, x^2\bigr)$, and for $x\geq0$ we use $|\mathrm{e}^{-x}-1+x|\leq x^2/2$. Using the fact that for complex numbers $w_k, z_k$ with modulus $\leq 1$,
\begin{equation}\label{feller.1.1}
    \Big| \prod_k w_k - \prod_k z_k \Big| \leq \min\Bigl(2,\sum_k |w_k - z_k|\Bigr),
\end{equation}
with $w_k=\E[\mathrm{e}^{is\xi_k}\mid\mathcal{F}_{f(t)}]$ and $z_k=\mathrm{e}^{-s^2v_k/2}$, we obtain from \eqref{eq:3.3}
\begin{equation}\label{feller2.2}
    \Biggl| \E\left[\mathrm{e}^{is\hat{S}(t)}\right] - \E\Biggl[ \exp\Bigl(-\frac{s^2}{2}\sum_{k=1}^{n_t}v_k\Bigr) \Biggr] \Biggr| 
    \leq \E\Biggl[ \sum_{k=1}^{n_t} |R_{s\xi_k}| \Biggr]+\E\Biggl[\min\Bigl(2,\frac{s^4}{8}\sum_{k=1}^{n_t}v_k^2\Bigr)\Biggr].
\end{equation}
For every $\e>0$, the error terms $|R_{s\xi_k}|$ are bounded by
\begin{align}
    |R_{s\xi_k}| \leq \min\Bigl( \frac{|s\xi_k|^3}{6}, \, |s\xi_k|^2 \Bigr)
    \leq |s|^3\e\,\xi_k^2 + s^2\xi_k^2\, \ind{|\xi_k| \geq \e}.
\end{align}
By \textbf{(Cov)}, \textbf{(Dist)} and the Cauchy--Schwarz inequality,
\begin{equation}\label{eq:3.8}
    \limsup_{t\to\infty}\E\Bigl[\sum_{k=1}^{n_t}v_k\Bigr]=\limsup_{t\to\infty}\E\Bigl[\sum_{k=1}^{n_t}\xi_k^2\Bigr]\leq c<\infty.
\end{equation}
Together with the Lindeberg condition \textbf{(Lind)}, we get
\begin{equation}\label{eq:lindeberg.1000}
    \limsup_{t\to\infty} \E\Biggl[ \sum_{k=1}^{n_t} |R_{s\xi_k}| \Biggr] \leq c\,|s|^3\e .
\end{equation}
Since $\e>0$ is arbitrarily small, the first term on the right-hand side of \eqref{feller2.2} converges to zero. For the second term, note that
\begin{equation}\label{eq:5.29}
    \max_{k\leq n_t}v_k\leq \e^2+\sum_{k=1}^{n_t}\E\bigl[\xi_k^2\,\ind{|\xi_k|\geq\e}\,\big|\,\mathcal{F}_{f(t)}\bigr].
\end{equation}
By \textbf{(Lind)} and since $\e>0$ is arbitrary, $\max_kv_k\to0$ in probability, while $\sum_kv_k$ is tight by \eqref{eq:3.8}. Hence $\sum_kv_k^2\leq\max_kv_k\sum_kv_k\to0$ in probability, and the second term in \eqref{feller2.2} vanishes by bounded convergence.

Finally, by \eqref{eq:5.26}, \textbf{(Cov)} and the joint convergence in \textbf{(Dist)}, $\sum_{k}v_k\Rightarrow\sum_{i,j=1}^mC_{ij}Z_{ij}$, and therefore
\begin{equation}\label{eq:5.28}
    \E\left[\mathrm{e}^{is\hat{S}(t)}\right]
    \to \E\Biggl[ \exp\Big(-\frac{s^2}{2}\sum_{i,j=1}^m C_{ij}Z_{ij}\Big) \Biggr],
\end{equation}
which concludes the proof.
\end{proof}

\section{A CREM-CREM coupling}
\label{sec:coupling}

To compare CREM fields with different speed functions, especially in the complex-valued setting where standard Gaussian comparison inequalities fail, we introduce a novel strong coupling. This coupling allows us to compare a given CREM $X$ with another, potentially simpler CREM $\tilde{X}$ (such as standard branching Brownian motion) defined on the same underlying tree. We achieve this by pathwise representation of their difference in terms of the increments of a standard branching Brownian motion, effectively isolating the discrepancy.

\begin{theorem}[CREM-CREM coupling]\label{thm.comp} 
Let $\mathbb{T}$ be a Galton--Watson tree embedded in continuous time up to time $t$. Let $X$ and $\tilde X$ be CREMs on $\mathbb{T}$ with non-decreasing, absolutely continuous covariance functions $A$ and $\tilde{A}$, respectively, with $A(0)=\tilde A(0)=0$. Let $d(v,w)$ denote the time of the most recent common ancestor of $v, w \in \mathbb{T}$, and let $|v|$ denote the time at which $v$ lives.

Then, there exists a joint probability space supporting $X$, $\tilde{X}$, and a standard branching Brownian motion $h$ on $\mathbb{T}$ (having covariance $\E[h(v)h(w)] = d(v,w)$), such that for all $v \in \mathbb{T}$,
\begin{equation}
\label{sec:coupling-representation}
X(v)-\tilde{X}(v) = \int_0^{|v|} \Bigl( \sqrt{A'(s/t)} -\sqrt{\tilde{A}'(s/t)}\Bigr)\,\dd h_v(s),
\end{equation}
where $h_v(s)$ denotes the value of $h$ at the ancestor of $v$ at time $s\le|v|$. The motion $h$ can be chosen independently of $t$.
\end{theorem}

\begin{proof}
Let $h$ be a standard branching Brownian motion on $\mathbb{T}$. Conditionally on the tree, $(h_v(s))_{s\le|v|}$ is a standard Brownian motion for every $v\in\mathbb{T}$, and we define the Wiener integrals
\begin{align}
    \label{eq:crem-path-sum}
    X(v) := \int_0^{|v|}\sqrt{A'(s/t)}\,\dd h_v(s),
    \qquad
    \tilde{X}(v) := \int_0^{|v|}\sqrt{\tilde{A}'(s/t)}\,\dd h_v(s),
\end{align}
which are well-defined since $\int_0^tA'(s/t)\,\dd s=tA(1)<\infty$, and similarly for $\tilde A$.

By construction, $X$ is a centered Gaussian process. Let $u, v \in \mathbb{T}$. The paths $h_u$ and $h_v$ coincide up to time $d(u,v)$ and have independent increments afterwards. Hence, by the It\^o isometry,
\begin{align}
    \label{eq:covariance-computation}
    \E[X(u) X(v)] 
    &= \int_0^{d(u,v)}A'(s/t)\,\dd s = t A(d(u,v)/t).
\end{align}
This exactly matches the defining covariance structure of the CREM. The identical argument confirms that $\tilde{X}$ has covariance $t\tilde{A}(d(u,v)/t)$. Taking the difference in \eqref{eq:crem-path-sum} yields \eqref{sec:coupling-representation}, completing the proof.
\end{proof}

\begin{lemma}[Initial CREM-BBM approximation]
Let $X$ and $\tilde X$ be coupled as in Theorem~\ref{thm.comp}. Assume that $A \in C^2([0,1])$ such that $A'(0) = a_b^2 > 0$. Let $\tilde X$ be the reference branching Brownian motion equipped with the linear speed function $\tilde A(x) := a_b^2 x$. 

Then, there exists a constant $C > 0$ depending only on $\|A''\|_\infty$ and $a_b$ such that for any time horizon $t > 0$, any $r \in [0, t]$, and any $v \in \mathbb{T}_r$ (the tree restricted to time $r$), conditionally on the tree,
\begin{align} 
\E\bigl[\vert X(v)-\tilde X(v)\vert^2\bigr] \leq C \frac{r^3}{t^2}.
\end{align}
\end{lemma}

\begin{proof}
By \eqref{sec:coupling-representation} and the It\^o isometry, the left-hand side equals $\int_0^{|v|}(\sqrt{A'(s/t)}-a_b)^2\,\dd s$. Using $|\sqrt{a} - \sqrt{b}| \le|a-b|/\sqrt{b}$ for $a\geq0$, $b > 0$, and the mean value theorem,
\begin{align}
\left| \sqrt{A'(s/t)} - a_b \right| \le \frac{|A'(s/t)-A'(0)|}{a_b}\le\frac{\|A''\|_\infty}{a_b}\,\frac st .
\end{align}
Squaring and integrating over $s\le|v|\le r$ proves the claim with $C = \|A''\|_\infty^2 / (3a_b^2)$.
\end{proof}

\section{Proof of CLT in phases F, FE and E via Lindeberg-Feller}
\label{sec:f-fe}

In this section, we use Theorem~\ref{Thm.Lindeberg2} to establish central limit theorems for suitably rescaled partition functions in Phases~F, FE and E.

\subsection{Application of the Lindeberg--Feller-type result in the high-temperature regime}

In this section, we apply Theorem~\ref{Thm.Lindeberg2} to the partition function \eqref{eq:real.1}.
To treat Phases $F$ and $FE$ simultaneously, recall \eqref{eq:gamma} and define, for $\beta=\sigma+i\tau$,
\begin{equation}\label{Eq.cov.1}
N_{\tau,\sigma}(t)
:=  f(\beta)\exp\Big\{-t-\tfrac t2\big(\sigma^2-\tau^2+(\sigma^2+\tau^2)A(\gamma)-\gamma\big)\Big\}
\sum_{k=1}^{n(t)} e^{\sigma x_k(t)+i\tau y_k(t)}.
\end{equation}
Here
\begin{equation}
f(\beta):=
\begin{cases}
1, & \beta\in F,\\[0.2em]
t^{-1/4}, & \beta\in FE\cup\partial_{F,FE},
\end{cases}
\end{equation}
and $\partial_{F,FE}$ is defined in \eqref{eq:phases}. For $\gamma=1$, the prefactor reduces to
\begin{equation}
f(\beta)\exp\bigl(-t(\tfrac12+\sigma^2)\bigr).
\end{equation}
Fix $\epsilon\in(0,\gamma)$ and decompose $N_{\tau,\sigma}(t)$ at time $\epsilon t$,
\begin{equation}\label{eq:decomp-N}
N_{\tau,\sigma}(t)=\sum_{k=1}^{n(\epsilon t)} b_k(\epsilon,t)\,U^{(k)}(\epsilon,t),
\end{equation}
where
\begin{align}\label{eq_U}
b_k(\epsilon,t)
&:=\exp\Big\{-\bigl(\tfrac{\epsilon}{2}+\sigma^2A(\epsilon)\bigr)t+\sigma x_k(\epsilon t)+i\tau y_k(\epsilon t)\Big\},\\
U^{(k)}(\epsilon,t)
&:= f(\beta)\exp\Big\{-\sigma^2\bigl(A(\gamma)-A(\epsilon)\bigr)t-(1-\tfrac{\gamma+\epsilon}{2})t-\tfrac12(\sigma^2-\tau^2)\bigl(1-A(\gamma)\bigr)t\Big\}\nonumber\\
&\hspace{2.7em}\times
\sum_{l=1}^{n((1-\epsilon)t)} \exp\bigl\{\sigma x_l^{(k)}((1-\epsilon)t)+i\tau y_l^{(k)}((1-\epsilon)t)\bigr\}.
\end{align}

To prove convergence of $N_{\tau,\sigma}(t)$ it suffices to prove joint convergence of its real and imaginary parts. Writing $b_k=b_k(\epsilon,t)$ and $U^{(k)}=U^{(k)}(\epsilon,t)$, we have
\begin{align}\label{ReIm.1}
\Ree N_{\tau,\sigma}(t)
&=\sum_{k=1}^{n(\epsilon t)} \Ree(b_k)\Ree(U^{(k)})-\sum_{k=1}^{n(\epsilon t)} \Imm(b_k)\Imm(U^{(k)}),\nonumber\\
\Imm N_{\tau,\sigma}(t)
&=\sum_{k=1}^{n(\epsilon t)} \Ree(b_k)\Imm(U^{(k)})+\sum_{k=1}^{n(\epsilon t)} \Imm(b_k)\Ree(U^{(k)}).
\end{align}

To apply Theorem~\ref{Thm.Lindeberg2}, it remains to establish asymptotics for the second moments of $U^{(k)}(\epsilon,t)$. These are provided by the following proposition.

\begin{proposition}\label{prop.Uk}
Recall \eqref{eq:phases} and let $\epsilon\in(0,\gamma)$. In (i) and (ii), assume in addition Assumption~\ref{nondeg}. For each fixed $k$:

\begin{enumerate}
\item[\textup{(i)}]\label{i:lemmab3.1:i}
If $\beta\in FE$, then
\begin{equation}\label{B3.1}
\lim_{t\to\infty}\E\bigl[|U^{(k)}(\epsilon,t)|^2\bigr]
=K\sqrt{\frac{2\pi A'(\gamma)}{|A''(\gamma)|}}
=:C(\beta).
\end{equation}

\item[\textup{(ii)}]\label{i:lemmab3.1:ii}
If $\beta\in\partial_{F,FE}$, then
\begin{equation}\label{B3.2}
\lim_{t\to\infty}\E\bigl[|U^{(k)}(\epsilon,t)|^2\bigr]
=\frac12\,K\sqrt{\frac{2\pi A'(1)}{|A''(1)|}}
=:C(\beta).
\end{equation}

\item[\textup{(iii)}]\label{i:lemmab3.1:iii}
If $\beta\in F$, then
\begin{equation}\label{B3.3}
\lim_{t\to\infty}\E\bigl[|U^{(k)}(\epsilon,t)|^2\bigr]
=1+\frac{K}{(\sigma^2+\tau^2)A'(1)-1}
=:C(\beta).
\end{equation}

\item[\textup{(iv)}]\label{i:lemmab3.1:iv}
If $\tau\neq 0$, then
\begin{equation}\label{ReIm.2}
\lim_{t\to\infty}\E\bigl[U^{(k)}(\epsilon,t)^2\bigr]=0.
\end{equation}
\end{enumerate}
\end{proposition}

\begin{proof}
We begin by computing the second moment with complex conjugation. Expanding the square gives
\begin{align}\label{B3.2.0}
\E\Bigg[\sum_{l,l'=1}^{n((1-\epsilon)t)}
\exp\big\{\sigma x_l^{(k)}+i\tau y_l^{(k)}+\sigma x_{l'}^{(k)}-i\tau y_{l'}^{(k)}\big\}\Bigg],
\end{align}
where we suppress the time argument $(1-\epsilon)t$ for readability.

Let $\rho$ denote the correlation coefficient and write
\begin{equation}
y=\rho x+\sqrt{1-\rho^2}\,z,
\end{equation}
so that, conditionally on the tree, $x$ and $z$ are independent. Setting $\lambda=\sigma+i\tau\rho$, we can rewrite \eqref{B3.2.0} as
\begin{align}\label{B3.2.1}
\E\Bigg[\sum_{l,l'}
\exp\{\lambda x_l^{(k)}+\overline{\lambda}x_{l'}^{(k)}\}
\exp\{i\sqrt{1-\rho^2}\tau(z_l^{(k)}-z_{l'}^{(k)})\}\Bigg].
\end{align}
Taking expectation over the $z$-variables produces the  factor
\begin{equation}
\exp\big\{-(t-tA(d(x_l,x_{l'})/t+\epsilon))(1-\rho^2)\tau^2\big\}.
\end{equation}

Applying the many-to-two lemma, the expectation splits into a diagonal and an off-diagonal term:
\begin{align}\label{ReIm.3}
\E\Bigg[&\sum_{l=1}^{n((1-\epsilon)t)} e^{2\sigma x_l^{(k)}}\Bigg]
+K\int_0^{(1-\epsilon)t}\! \dd s\,
e^{2(1-\epsilon)t-s+(\sigma^2-\tau^2)(t-tA(s/t+\epsilon))}
\nonumber\\
&\times
\int_{\mathbb R}\frac{\dd x}{\sqrt{2\pi t(A(s/t+\epsilon)-A(\epsilon))}}
\exp\Big\{2\sigma x-\frac{x^2}{2t(A(s/t+\epsilon)-A(\epsilon))}\Big\}.
\end{align}

The diagonal term can be evaluated explicitly as
\begin{equation}
\exp\big\{(1-\epsilon)t+2\sigma^2 t(A(1)-A(\epsilon))\big\},
\end{equation}
while the Gaussian integral in the off-diagonal term yields
\begin{equation}
\exp\big\{2\sigma^2 t(A(s/t+\epsilon)-A(\epsilon))\big\}.
\end{equation}
Substituting this back, multiplying by the squared prefactor from \eqref{eq_U}, and performing the change of variables $s\mapsto s+\epsilon t$, we find that, up to the diagonal term (which after normalization equals $f(\beta)^2\eee^{tg(1)}$), the full expression reduces to
\begin{align}\label{ReIm.6}
\E\bigl[|U^{(k)}(\epsilon,t)|^2\bigr]
= f(\beta)^2 K t \int_{\epsilon}^{1} \exp\{t g(s)\}\,\dd s,
\end{align}
where
\begin{equation}\label{eq:g-def}
g(s)=-s+\gamma+(\sigma^2+\tau^2)\bigl(A(s)-A(\gamma)\bigr).
\end{equation}
By construction $g(\gamma)=0$.
The behavior of the integral is therefore governed by the maximizers of $g$.
Since $A$ is strictly concave, $A'$ is strictly decreasing, and the defining equation
\begin{equation}\label{eq:saddle}
(\sigma^2+\tau^2)A'(\gamma)=1
\end{equation}
implies
\begin{equation}
g'(s)=-1+(\sigma^2+\tau^2)A'(s),
\qquad g'(\gamma)=0,
\qquad g''(\gamma)=(\sigma^2+\tau^2)A''(\gamma)<0,
\end{equation}
where the last inequality is Assumption~\ref{nondeg} (used only for $\beta\in FE\cup\partial_{F,FE}$).
Thus $\gamma$ is the unique maximizer of $g$ on $[\epsilon,1]$, and $g(s)<0$ for $s\neq\gamma$.
We now consider the different regimes.

If $\beta\in FE$, then $\gamma\in(0,1)$ and in particular $g(1)<0$, so the diagonal term is exponentially negligible. The integral in \eqref{ReIm.6} is therefore dominated by a neighborhood of $\gamma$. Expanding $g$ to second order at $\gamma$,
\begin{equation}
g(s)=\tfrac12 g''(\gamma)(s-\gamma)^2 + o\big((s-\gamma)^2\big),
\end{equation}
and making the substitution $u=\sqrt{t}(s-\gamma)$, together with $f(\beta)^2=t^{-1/2}$, we obtain
\begin{equation}
\E\bigl[|U^{(k)}(\epsilon,t)|^2\bigr]
\longrightarrow K\sqrt{\frac{2\pi A'(\gamma)}{|A''(\gamma)|}},
\end{equation}
which proves \eqref{B3.1}.

If $\beta\in \partial_{F,FE}$, then $\gamma=1$, and the maximizer of $g$ lies at the boundary.
The same expansion as above applies, but now only from one side, so that one obtains half of the Gaussian contribution, yielding \eqref{B3.2}.

If $\beta\in F$, then again $\gamma=1$, but now $(\sigma^2+\tau^2)A'(1)>1$, and so $g'(s)>0$ for all $s<1$.
Hence $g$ is strictly increasing and its maximum is attained at $s=1$.

To evaluate the integral, we expand $A$ at $1$:
\begin{equation}
A(s)=1+A'(1)(s-1)+o(s-1),
\end{equation}
which gives
\begin{equation}
g(s)=-(s-1)+(\sigma^2+\tau^2)A'(1)(s-1)+o(s-1)
= -c(1-s)+o(1-s),
\end{equation}
where $c=(\sigma^2+\tau^2)A'(1)-1>0$.
Restricting the integral to a neighborhood of $1$ and setting $u=t(1-s)$, we arrive at
\begin{equation}
\E\bigl[|U^{(k)}(\epsilon,t)|^2\bigr]
= 1+K \int_0^{\delta t} e^{-cu+o(u)}\,\dd u+o(1)
\longrightarrow 1+\frac{K}{c},
\end{equation}
which proves \eqref{B3.3}.

Finally, we consider the second moment without complex conjugation and assume $\tau\neq 0$.
Repeating the above computation yields
\begin{equation}
\E\bigl[U^{(k)}(\epsilon,t)^2\bigr]
= f(\beta)^2 K t \int_{\epsilon}^1 \exp\{t g_2(s)\}\,\dd s,
\end{equation}
where $g_2$ is complex-valued with
\begin{equation}
\Ree g_2(s)=g(s)-2\tau^2\bigl(A(s)-A(\epsilon)\bigr).
\end{equation}
Indeed, compared with the computation of $\E[|U^{(k)}|^2]$, the real part of the Gaussian exponent of the off-diagonal term changes by $-2\tau^2$ times the covariance $t(A(s)-A(\epsilon))$ of the two particles accumulated after time $\epsilon t$. Similarly, the real part of the exponent of the diagonal term decreases by $2\tau^2t(1-A(\epsilon))$.
We claim that
\begin{equation}\label{eq:sup-neg-short}
\sup_{s\in[\epsilon,1]} \Ree g_2(s)<0,
\end{equation}
so that the integral decays exponentially in $t$.
Indeed, $g\le 0$ on $[\epsilon,1]$ with equality only at $s=\gamma>\epsilon$, while $A(s)-A(\epsilon)>0$ for $s>\epsilon$ (recall that $A$ is strictly increasing, since $A'>0$ on $[0,1)$) and $\tau\neq0$.
Hence $\Ree g_2(s)<0$ for every $s\in[\epsilon,1]$, and \eqref{eq:sup-neg-short} follows by continuity and compactness. This proves \eqref{ReIm.2}.
\end{proof}

Next, we establish limits of sums involving $b_k(\e,t)$.
\begin{lemma}\label{lem.bk}
Under the same assumptions as above and for $\epsilon>0$ sufficiently small, the following holds:
\begin{enumerate}
    \item[\textup{(i)}]
    \begin{equation}
    \sum_{k=1}^{n(\epsilon t)} |b_k(\epsilon,t)|^2
    =\sum_{k=1}^{n(\epsilon t)}\exp\bigl\{2\sigma x_k(\epsilon t)-\epsilon t -2\sigma^2 t A(\epsilon)\bigr\}
    \;\Longrightarrow\; \widehat{\mathcal{M}}_{2\sigma a_b,0}.
    \end{equation}
    
    \item[\textup{(ii)}]
    \begin{equation}
    \sum_{k=1}^{n(\epsilon t)} b_k(\epsilon,t)^2 
    \;\Longrightarrow\; 0.
    \end{equation}
\end{enumerate}
\end{lemma}

\begin{proof}
\textit{Part (i).} 
The sum in (i) is the normalized partition function at time $\epsilon t$ of the real CREM with inverse temperature $2\sigma$. We bring it into the form of Theorem~\ref{phaseB1} by rescaling time and profile; no expansion of $A$ near $0$ is needed. Put
\begin{equation}
T:=\epsilon t,\qquad \lambda:=\frac{A(\epsilon)}{\epsilon},\qquad \tilde A(q):=\frac{A(\epsilon q)}{A(\epsilon)},\quad q\in[0,1].
\end{equation}
Then $\tilde A(0)=0$, $\tilde A(1)=1$, $\tilde A$ satisfies Assumption~\ref{weak}, and $\tilde A'(0)=A'(0)/\lambda$. For $s\le T$ we have $tA(s/t)=\lambda T\tilde A(s/T)$. Hence on $[0,T]$ we have $x=\sqrt\lambda\,\tilde x$, where $\tilde x$ is the CREM with profile $\tilde A$ and horizon $T$ on the same Galton--Watson tree, driven by the same branching Brownian motion as in Theorem~\ref{thm.comp}. With $\tilde\beta:=2\sigma\sqrt\lambda$ this gives the exact identity
\begin{equation}
\sum_{k=1}^{n(\epsilon t)}\eee^{2\sigma x_k(\epsilon t)-\epsilon t-2\sigma^2tA(\epsilon)}
=\eee^{-T(1+\tilde\beta^2/2)}\sum_{k=1}^{n(T)}\eee^{\tilde\beta\tilde x_k(T)},
\end{equation}
since $T\tilde\beta^2/2=2\sigma^2tA(\epsilon)$. The real parameter $\tilde\beta$ lies in Phase~E for the profile $\tilde A$, because $\tilde\beta^2\tilde A'(0)=4\sigma^2A'(0)<2$ by the strip condition $|\sigma|<\sqrt{\alpha_0/2}$. Theorem~\ref{phaseB1}, applied with $\tau=0$ and $T\to\infty$ ($\epsilon$ fixed), shows that the right-hand side converges in probability to $\widehat{\mathcal M}_{\tilde a_b\tilde\beta,0}$, where $\tilde a_b=\sqrt{\tilde A'(0)}$. Since $\tilde a_b\tilde\beta=2\sigma\sqrt{A'(0)}=2\sigma a_b$, this proves \textup{(i)}. Note that $\mathcal M_{2\sigma a_b,0}$ is in general not $L^2$-bounded (this needs $4\sigma^2A'(0)<1$); the proof above does not use $L^2$-boundedness.

\textit{Part (ii).}
Here we use $\tau\neq0$. Write $u:=\epsilon t$, fix $r>0$ and let $t$ be so large that $r<u$. For $s\le t$ let
\begin{equation}
\mathcal M(s):=\sum_{j=1}^{n(s)}\eee^{2\sigma x_j(s)-s-2\sigma^2tA(s/t)},
\qquad\text{so that}\quad \E[\mathcal M(s)]=1
\end{equation}
by the many-to-one lemma. We decompose at time $u-r$. For $1\le j\le n(u-r)$ let
\begin{equation}
\begin{gathered}
c_j:=\eee^{2\sigma x_j(u-r)+2i\tau y_j(u-r)-(u-r)-2\sigma^2tA(\epsilon-r/t)},
\\
S_j:=\sum_{k:\,i_k(u-r,u)=j}\eee^{2\sigma(x_k(u)-x_j(u-r))+2i\tau(y_k(u)-y_j(u-r))-r-2\sigma^2t(A(\epsilon)-A(\epsilon-r/t))}.
\end{gathered}
\end{equation}
Then $\sum_{k=1}^{n(u)}b_k(\epsilon,t)^2=\sum_{j=1}^{n(u-r)}c_jS_j$ and $\sum_j|c_j|=\mathcal M(u-r)$.
Conditionally on $\cF_{u-r}$, the $S_j$ are i.i.d.\ and independent of $(c_j)_j$. The increments of $x$ and $y$ are centred Gaussians with variance $t(A(\epsilon)-A(\epsilon-r/t))$ and correlation $\rho$, so
\begin{equation}
\begin{gathered}
\E[S_j]=\exp\{(-2\tau^2+4i\rho\sigma\tau)t(A(\epsilon)-A(\epsilon-r/t))\},
\\
|\E[S_j]|=\eee^{-2\tau^2t(A(\epsilon)-A(\epsilon-r/t))}\le \eee^{-2\tau^2A'(\epsilon)r},
\end{gathered}
\end{equation}
since $t(A(\epsilon)-A(\epsilon-r/t))\ge A'(\epsilon)r$ by concavity. Moreover, $\E|S_j|^2\le C_r$ with $C_r<\infty$ independent of $t$. Indeed, let $N_j$ be the number of descendants of $j$ at time $u$; it has the law of $n(r)$. By the Cauchy--Schwarz inequality,
\[
|S_j|^2\le N_j\sum_{k:\,i_k(u-r,u)=j}\eee^{4\sigma(x_k(u)-x_j(u-r))-2r-4\sigma^2t(A(\epsilon)-A(\epsilon-r/t))}.
\]
 Conditionally on the tree, each increment $x_k(u)-x_j(u-r)$ is centred Gaussian with variance $t(A(\epsilon)-A(\epsilon-r/t))\le A'(0)r$. Hence
\begin{equation}
\E|S_j|^2\le \eee^{-2r+4\sigma^2A'(0)r}\,\E\bigl[n(r)^2\bigr]=:C_r,
\end{equation}
which is finite because $K<\infty$. We split
\begin{equation}
\sum_{k=1}^{n(u)}b_k(\epsilon,t)^2
=\underbrace{\sum_{j}c_j\bigl(S_j-\E[S_j]\bigr)}_{=:I}
+\underbrace{\E[S_1]\sum_{j}c_j}_{=:II}.
\end{equation}
\emph{Term $II$.} $|II|\le \eee^{-2\tau^2A'(\epsilon)r}\mathcal M(u-r)$, hence $\P(|II|>\eta)\le \eee^{-2\tau^2A'(\epsilon)r}/\eta$ for every $\eta>0$ by Markov's inequality.

\emph{Term $I$.} Conditionally on $\cF_{u-r}$, $I$ is a sum of independent centred terms, so
\begin{equation}
\E\bigl[|I|^2\,\big|\,\cF_{u-r}\bigr]=\sum_j|c_j|^2\Var(S_j)\le C_r\,\max_j|c_j|\;\mathcal M(u-r).
\end{equation}
We claim that $\max_j|c_j|\to0$ in probability as $t\to\infty$. By the many-to-one lemma and the Gaussian tail bound, with probability tending to one, $\max_j|x_j(u-r)|\le(1+o(1))\sqrt{2(u-r)\,tA(\epsilon-r/t)}$. On this event,
\begin{equation}
\begin{aligned}
\max_j|c_j|&\le \exp\Bigl\{-\Bigl(\sqrt{u-r}-|\sigma|\sqrt{2tA(\epsilon-r/t)}\Bigr)^2+o(u)\Bigr\}\\
&\le \exp\Bigl\{-(u-r)\bigl(1-|\sigma|\sqrt{2A'(0)}\bigr)^2+o(u)\Bigr\}\to0,
\end{aligned}
\end{equation}
because $tA(\epsilon-r/t)\le A'(0)(u-r)$ by concavity and $|\sigma|\sqrt{2A'(0)}<1$ by the strip condition $|\sigma|<\sqrt{\alpha_0/2}$. This proves the claim. Since $\E[\mathcal M(u-r)]=1$, the family $\mathcal M(u-r)$ is tight, so $\max_j|c_j|\,\mathcal M(u-r)\to0$ in probability. The conditional Chebyshev inequality and bounded convergence then give
$\P(|I|>\eta)\le\E\bigl[\min\{1,\,C_r\max_j|c_j|\,\mathcal M(u-r)/\eta^2\}\bigr]\to0$.

Combining both terms,
$\limsup_{t\to\infty}\P\bigl(|\sum_{k}b_k(\epsilon,t)^2|>2\eta\bigr)\le \eee^{-2\tau^2A'(\epsilon)r}/\eta$ for every $r>0$. Since $A'(\epsilon)>0$ and $\tau\ne0$, letting $r\to\infty$ proves \textup{(ii)}.
\end{proof}

The last proposition and the last lemma allow us to deduce the following asymptotics.

\begin{proposition}\label{prop.cov}
Recall the phase-dependent constant $C(\beta)$ from Proposition~\ref{prop.Uk}. Analogous to Theorem~\ref{phaseB1}, let $\widehat{\mathcal{M}}_{\sqrt{A'(0)}2\s,0}$ denote a coupled realization of the limit random variable $\mathcal{M}_{\sqrt{A'(0)}2\s,0}$ defined on the same underlying Galton--Watson tree as $X$ and $Y$. For $\beta \in FE \cup F \cup \partial_{F, FE}$ and $\epsilon\in(0,\g)$ sufficiently small, the following hold:
\begin{enumerate}
    \item[\textup{(i)}] \label{i:prop5.5.i} 
    \begin{equation}
    \begin{aligned}
        &\lim_{t\to\infty}\E\big[ (\Ree U^{(k)}(\e,t))^2 \big] 
        = \lim_{t\to\infty}\E\big[ (\Imm U^{(k)}(\e,t))^2 \big] 
        = \frac{1}{2}C(\beta), 
        \\[1ex]
        &\lim_{t\to\infty}\E\big[ \Ree U^{(k)}(\e,t)\Imm U^{(k)}(\e,t) \big] 
        = 0.
    \end{aligned}
    \end{equation}
    
    \item[\textup{(ii)}]  \label{i:prop5.5.ii}
    \begin{equation}
    \begin{aligned}
    &\sum_{k=1}^{n(\e t)} (\Ree b_k(\e,t))^2 
        \underset{t \to \infty}{\Longrightarrow} \frac{1}{2}\widehat{\mathcal{M}}_{\sqrt{A'(0)}2\s,0}\,, 
        \\[1ex]
        &\sum_{k=1}^{n(\e t)} (\Imm b_k(\e,t))^2 
        \underset{t \to \infty}{\Longrightarrow} \frac{1}{2}\widehat{\mathcal{M}}_{\sqrt{A'(0)}2\s,0}\,, 
        \\[1ex]
        &\sum_{k=1}^{n(\e t)} \Ree b_k(\e,t) \Imm b_k(\e,t) 
        \underset{t \to \infty}{\Longrightarrow} 0.
    \end{aligned}
    \end{equation}
\end{enumerate}
\end{proposition}

\begin{proof}
We use the elementary identities
\begin{equation}
|z|^2 = (\Ree z)^2 + (\Imm z)^2,
\qquad
z^2 = (\Ree z)^2 - (\Imm z)^2 + 2i\,\Ree z\,\Imm z.
\end{equation}
Solving for the real and imaginary parts yields
\begin{equation}\label{eq:real-imag-identities}
(\Ree z)^2 = \frac{|z|^2 + \Ree(z^2)}{2}, 
\quad
(\Imm z)^2 = \frac{|z|^2 - \Ree(z^2)}{2},
\quad
\Ree z\,\Imm z = \frac{\Imm(z^2)}{2}.
\end{equation}

\textit{Proof of \ref{i:prop5.5.i}.}
Applying \eqref{eq:real-imag-identities} with $z=U^{(k)}(\epsilon,t)$, we obtain
\begin{align}
\E\big[(\Ree U^{(k)})^2\big]
&= \frac{1}{2}\Big(\E\big[|U^{(k)}|^2\big] + \Ree \E\big[U^{(k)2}\big]\Big), \\
\E\big[(\Imm U^{(k)})^2\big]
&= \frac{1}{2}\Big(\E\big[|U^{(k)}|^2\big] - \Ree \E\big[U^{(k)2}\big]\Big), \\
\E\big[\Ree U^{(k)}\,\Imm U^{(k)}\big]
&= \frac{1}{2}\Imm \E\big[U^{(k)2}\big].
\end{align}
By Proposition~\ref{prop.Uk}, we have
\begin{equation}
\E\big[|U^{(k)}(\epsilon,t)|^2\big] \longrightarrow C(\beta),
\qquad
\E\big[U^{(k)}(\epsilon,t)^2\big] \longrightarrow 0,
\end{equation}
so that both the real and imaginary parts vanish in the latter limit. Therefore,
\begin{equation}
\E[(\Ree U^{(k)})^2]
\to \frac{1}{2}C(\beta),
\qquad
\E[(\Imm U^{(k)})^2]
\to \frac{1}{2}C(\beta),
\qquad
\E[\Ree U^{(k)}\,\Imm U^{(k)}] \to 0,
\end{equation}
which proves \ref{i:prop5.5.i}.

\textit{Proof of \ref{i:prop5.5.ii}.}
Applying \eqref{eq:real-imag-identities} with $z=b_k(\epsilon,t)$ and summing over $k$, we obtain
\begin{align}
\sum_{k=1}^{n(\epsilon t)} (\Ree b_k)^2
&= \frac{1}{2}\sum_{k=1}^{n(\epsilon t)} \Big(|b_k|^2 + \Ree(b_k^2)\Big), \\
\sum_{k=1}^{n(\epsilon t)} (\Imm b_k)^2
&= \frac{1}{2}\sum_{k=1}^{n(\epsilon t)} \Big(|b_k|^2 - \Ree(b_k^2)\Big), \\
\sum_{k=1}^{n(\epsilon t)} \Ree b_k\,\Imm b_k
&= \frac{1}{2}\sum_{k=1}^{n(\epsilon t)} \Imm(b_k^2).
\end{align}
By Lemma~\ref{lem.bk}(i), we have
\begin{equation}
\sum_{k=1}^{n(\epsilon t)} |b_k(\epsilon,t)|^2
\Longrightarrow \widehat{\mathcal{M}}_{\sqrt{A'(0)}2\s,0},
\end{equation}
while Lemma~\ref{lem.bk}(ii) implies
\begin{equation}
\sum_{k=1}^{n(\epsilon t)} b_k(\epsilon,t)^2 \Longrightarrow 0.
\end{equation}
Taking real and imaginary parts, we deduce
\begin{equation}
\sum_{k=1}^{n(\epsilon t)} \Ree(b_k^2)
\Longrightarrow 0,
\qquad
\sum_{k=1}^{n(\epsilon t)} \Imm(b_k^2)
\Longrightarrow 0.
\end{equation}
Combining these limits yields
\begin{align}
\sum_{k=1}^{n(\epsilon t)} (\Ree b_k)^2
\Longrightarrow \frac{1}{2}\widehat{\mathcal{M}}_{\sqrt{A'(0)}2\s,0},\quad 
\sum_{k=1}^{n(\epsilon t)} (\Imm b_k)^2
\Longrightarrow \frac{1}{2}\widehat{\mathcal{M}}_{\sqrt{A'(0)}2\s,0}, 
\end{align}
as well as $\sum_{k=1}^{n(\epsilon t)} \Ree b_k\,\Imm b_k
\Longrightarrow 0$, which proves \ref{i:prop5.5.ii}.
\end{proof}

Next, we verify the Lindeberg Condition. 

\begin{lemma}[Lindeberg condition]\label{lem.lindeberg}
For every $\delta>0$,
\begin{equation}\label{eq:lindeberg-final}
\lim_{t\to\infty}\,
\E\Bigg[
\sum_{k=1}^{n(\e t)}
\Big|\langle b_k(\e,t),\,\hat U^{(k)}(\e,t)\rangle\Big|^2\,
\mathbbm{1}\Big\{\Big|\langle b_k(\e,t),\,\hat U^{(k)}(\e,t)\rangle\Big|\ge \delta\Big\}
\Bigg]
=0,
\end{equation}
where $b_k(\e,t)\in\R^m$ is $\FF_{\e t}$-measurable and $\hat U^{(k)}(\e,t)\in\R^m$ is defined by
\begin{equation}
\hat U^{(k)}(\e,t):=U^{(k)}(\e,t)-\E[U^{(k)}(\e,t)], 
\qquad
b_k(\e,t):=\bigl(b_k^{(i)}(\e,t)\bigr)_{i\in[m]}.
\end{equation}
In our application $m=2$ with
\begin{equation}
b_k(\e,t)=\bigl(\Ree b_k(\e,t),\,\Imm b_k(\e,t)\bigr),
\quad
U^{(k)}(\e,t)=\bigl(\Ree U^{(k)}(\e,t),\,\Imm U^{(k)}(\e,t)\bigr).
\end{equation}
\end{lemma}
\begin{proof}[Proof of Lemma~\ref{lem.lindeberg}]
Set
\begin{equation}
X_{k,t}:=\langle b_k(\e,t),\,\hat U^{(k)}(\e,t)\rangle,
\qquad k\le n(\e t).
\end{equation}
We prove that for every $\delta>0$,
\begin{equation}
\E\left[
\sum_{k=1}^{n(\e t)} |X_{k,t}|^2 \ind{|X_{k,t}|\ge \delta}
\right]\xrightarrow[t\to\infty]{}0.
\end{equation}
As usual, it suffices to verify a Lyapunov-type condition: namely, that there exists $\eta>0$ such that
\begin{equation}\label{eq:lyapunov-cond-app}
\E\left[
\sum_{k=1}^{n(\e t)} |X_{k,t}|^{2+\eta}
\right]\xrightarrow[t\to\infty]{}0.
\end{equation}
Indeed, the elementary bound
\begin{equation}
|x|^2\ind{|x|\ge \delta} \le \delta^{-\eta} |x|^{2+\eta}
\end{equation}
reduces the claim to \eqref{eq:lyapunov-cond-app}.

We now analyse $X_{k,t}$. Writing things explicitly,
\begin{equation}
X_{k,t} = \langle b_k(\e,t),\,\hat \xi_{k,t}\rangle,
\end{equation}
where $\hat \xi_{k,t}\in\R^m$ denotes the \emph{centred partition function issued from the $k$-th particle at time $\e t$}, i.e.
it is the centred contribution of the subtree rooted at particle $k$ at time $\e t$. 
Conditionally on $\FF_{\e t}$, the family $\{\hat \xi_{k,t}\}_{k\le n(\e t)}$ is independent and independent of $\{b_k(\e,t)\}_{k}$, which is $\FF_{\e t}$-measurable.

To control moments, let $p\in(2,(\sigma^2A'(0))^{-1})$ with $p\le2+\eta_0$, which exists in the high-temperature regime $\sigma^2A'(0)<1/2$. By Lemma~\ref{lem:moment-bound-inductive}, there exists $C_p<\infty$ such that
\begin{equation}
\E\bigl[\|\xi_{k,t}\|_2^p \mid \FF_{\e t}\bigr]\le C_p
\qquad\text{a.s.}
\end{equation}
Since $\hat \xi_{k,t}=\xi_{k,t}-\E[\xi_{k,t}]$, the triangle inequality in $L^p$ yields
\begin{equation}
\|\hat \xi_{k,t}\|_{p}
\le \|\xi_{k,t}\|_{p} + \|\E[\xi_{k,t}]\|
\le 2\|\xi_{k,t}\|_{p},
\end{equation}
and thus, after possibly enlarging $C_p$,
\begin{equation}\label{eq:centered-moment-app}
\E\bigl[\|\hat \xi_{k,t}\|_2^p \mid \FF_{\e t}\bigr]\le C_p
\qquad\text{a.s.}
\end{equation}
Fix $\eta>0$ such that $2+\eta<p$. By the Cauchy--Schwarz inequality,
\begin{equation}
|X_{k,t}| = |\langle b_k(\e,t),\,\hat \xi_{k,t}\rangle|
\le \|b_k(\e,t)\|_2\,\|\hat \xi_{k,t}\|_2.
\end{equation}
Raising to the power $2+\eta$ and using \eqref{eq:centered-moment-app}, we obtain
\begin{align}
\E\bigl[ |X_{k,t}|^{2+\eta} \mid \FF_{\e t}\bigr]
&\le \|b_k(\e,t)\|_2^{2+\eta}\,
\E\bigl[\|\hat \xi_{k,t}\|_2^{2+\eta} \mid \FF_{\e t}\bigr] \\
&\le C_\eta\,\|b_k(\e,t)\|_2^{2+\eta},
\end{align}
for some constant $C_\eta<\infty$.

Taking expectations and summing over $k$ yields
\begin{equation}
\E\left[
\sum_{k=1}^{n(\e t)} |X_{k,t}|^{2+\eta}
\right]
\le C_\eta\,
\E\left[
\sum_{k=1}^{n(\e t)} \|b_k(\e,t)\|_2^{2+\eta}
\right].
\end{equation}
By Lemma~\ref{lem.X}, the right-hand side converges to zero as $t\to\infty$ (for $\e$ sufficiently small). This proves \eqref{eq:lyapunov-cond-app}.
Thus, the triangular array $(X_{k,t})$ is uniformly integrable in $L^{2+\eta}$, while the coefficients $(b_k(\e,t))$ vanish in $L^{2+\eta}$, which together yield the Lyapunov condition and hence the desired Lindeberg condition.
\end{proof}

We rewrite the $\XX_{\beta,\rho}(t)$ by conditioning on $\mathcal{F}_{\epsilon t}$ as 
\be
\XX_{\beta,\rho}(t)= \sum_{k=1}^{n(\epsilon t)} e^{\s x_k(\epsilon t)+ i\tau y_k(\epsilon t) }\sum_{j=1}^{n^{(k)}((1-\epsilon)t)} e^{\s x_j^{(k)}((1-\epsilon) t)+ i \tau y_j^{(k)}((1-\epsilon )t)} \equiv \sum_{k=1}^{n(\epsilon t)} X_{\e,k}  Y^{(k)}_{\e,t}.  
\ee
We show that
\begin{lemma}\label{lem.X}
For $2<p< (\sigma^2 A'(0))^{-1}$ and $\epsilon > 0$ sufficiently small,
\begin{equation}
\mathbb{E}\left[\sum_{k=1}^{n(\epsilon t)} |b_k(\epsilon,t)|^p\right] \leq \exp\left(-c_1 t\right),
\end{equation}
where $c_1 = c_1(p,\sigma,A'(0),\epsilon) > 0$. In particular, the left-hand side is $o(1)$ as $t \to \infty$.
\end{lemma}
\begin{proof}
By definition, $|b_k(\epsilon,t)| = \exp\left(\sigma x_k(\epsilon t) - \frac{\epsilon t}{2} - \sigma^2 t A(\epsilon)\right)$, where $x_k(\epsilon t) \sim \mathcal{N}(0, tA(\epsilon))$. Using the many-to-one lemma:
\begin{align} \label{X.1}
    \mathbb{E}\left[\sum_{k=1}^{n(\epsilon t)} |b_k(\epsilon,t)|^p\right] 
    &= e^{\epsilon t} \mathbb{E}\left[ \exp\left( p\left(\sigma x_1(\epsilon t) - \frac{\epsilon t}{2} - \sigma^2 t A(\epsilon)\right) \right) \right]\nonumber\\
    &= e^{\epsilon t} \exp\left( \frac{p^2\sigma^2 tA(\epsilon)}{2} - \frac{p\epsilon t}{2} - p\sigma^2 t A(\epsilon) \right)\nonumber\\
    &= \exp\left( \epsilon t - \frac{p\epsilon t}{2} + \frac{p(p-2)\sigma^2 tA(\epsilon)}{2} \right)\nonumber\\
    &= \exp\left( \frac{(p-2)t}{2}\left(p \sigma^2A(\epsilon)-\epsilon\right) \right).
\end{align}
To show this converges to zero, we need $p \sigma^2A(\epsilon)-\epsilon < 0$. In the high-temperature region where our CLT applies, for $|\sigma| < \sqrt{\alpha_0/2}$ with $\alpha_0 := (A'(0))^{-1}$, we have $\sigma^2 < (2A'(0))^{-1}$. 
Since $A(0)=0$ and $A'$ is strictly decreasing (strict concavity), we have $A(\epsilon)=\int_0^\epsilon A'(u)\,\dd u < A'(0)\epsilon$.
Thus:
\begin{align}
p \sigma^2 A(\epsilon) - \epsilon < p \sigma^2 A'(0) \epsilon - \epsilon = \epsilon \left(p \sigma^2 A'(0) - 1\right).
\end{align}
For $p < (\sigma^2 A'(0))^{-1}$, we have $p \sigma^2 A'(0) < 1$, so the exponent in \eqref{X.1} is negative. Therefore:
\begin{align}
\mathbb{E}\left[\sum_{k=1}^{n(\epsilon t)} |b_k(\epsilon,t)|^p\right] \leq \exp\left(-c_1 t\right)
\end{align}
for some $c_1 = c_1(p,\sigma,A'(0),\epsilon) > 0$.

\end{proof}

\begin{lemma}[Bounded $2+\eta$ moments]
\label{lem:moment-bound-inductive}
Let $\XX_{[r, t]}$ be the partition function of the CREM subtree spanning the time interval $[r, t]$.
Fix $p$ with $2<p<(\sigma^2 A'(0))^{-1}$.
Then there exists $C_p<\infty$, independent of $r \in [0, t]$, such that
\begin{align}
\E|\XX_{[r, t]}|^p \;\le\; C_p\,\big(\E|\XX_{[r, t]}|^2\big)^{p/2}.
\end{align}
\end{lemma}

\begin{proof} The proof is divided into three steps. 

\emph{Step 1: Block Decomposition and Rosenthal's Inequality.}
Fix a macroscopic time step $\delta > 0$ (to be chosen later, independent of $t$). We bound the ratio 
\begin{align}
R(r) := \E|\XX_{[r, t]}|^p / (\E|\XX_{[r, t]}|^2)^{p/2}
\end{align}
by backward induction on the discrete grid of times $r_j = \max(t - j\delta, 0)$ for $j \ge 0$.

For any $r \in [0, t-\delta]$, the branching property yields the decomposition over the interval $[r, r+\delta]$:
\begin{align}
\XX_{[r, t]} = \sum_{k=1}^{n(\delta)} X_k Y_k,
\end{align}
where $n(\delta)$ is the number of particles at time $r+\delta$ descended from a single particle at time $r$, $X_k = \exp(\sigma x_k + i\tau y_k)$ are the edge weights over $[r, r+\delta]$, and $Y_k \stackrel{d}{=} \XX_{[r+\delta, t]}$ are the subtree partition functions. Conditional on the $\sigma$-algebra $\mathcal{F}_{r+\delta}$ generated by the branching Brownian motion up to time $r+\delta$, the variables $Y_k$ are independent.

Let $\hat{Y}_k = Y_k - \E Y_k$. We split the sum:
\begin{align}
\XX_{[r, t]} = \sum_{k=1}^{n(\delta)} X_k \hat{Y}_k + \E[Y_1] \sum_{k=1}^{n(\delta)} X_k.
\end{align}
By Minkowski's inequality, $\E[|\XX_{[r, t]}|^p \mid \mathcal{F}_{r+\delta}]$ is bounded up to a constant $c_p > 0$ by the sum of the $p$-th moments of these two terms. For the centered sum, we apply the complex Khintchine-Kahane (or Rosenthal) inequality conditionally on the edges $X_k$:
\begin{align}
\E\Big[\Big|\sum_{k=1}^{n(\delta)} X_k \hat{Y}_k\Big|^p \;\Big|\; \mathcal{F}_{r+\delta}\Big] 
\le c_p' \left( \sum_{k=1}^{n(\delta)} |X_k|^p \E|\hat{Y}_1|^p + \Big(\sum_{k=1}^{n(\delta)} |X_k|^2 \E|\hat{Y}_1|^2\Big)^{p/2} \right).
\end{align}
Taking the unconditional expectation of both parts yields the recursion:
\begin{align}
\label{eq:moment-recursion}
\E|\XX_{[r, t]}|^p \le \tilde{C}_p \Big( &\E\Big[\sum_{k=1}^{n(\delta)} |X_k|^p\Big] \E|\XX_{[r+\delta, t]}|^p  \\
&+ \E\Big[\Big(\sum_{k=1}^{n(\delta)} |X_k|^2\Big)^{p/2}\Big] (\E|\XX_{[r+\delta, t]}|^2)^{p/2} + \E\Big[\Big|\sum_{k=1}^{n(\delta)} X_k\Big|^p\Big] |\E Y_1|^p \Big).\nonumber 
\end{align}

\emph{Step 2: Normalizing by the Variance.}
Let $m_2(r) := \E|\XX_{[r, t]}|^2$. By evaluating the diagonal contribution to the second moment (since off-diagonal terms have non-negative real parts), we have the strict lower bound $m_2(r) \ge \E[\sum_{k=1}^{n(\delta)} |X_k|^2] m_2(r+\delta)$. Dividing \eqref{eq:moment-recursion} by $m_2(r)^{p/2}$ gives:
\begin{align}
\label{eq:ratio-recursion}
R(r) \le C_p \left( I_1 \cdot R(r+\delta) + I_2 \cdot 1 + I_3 \right),
\end{align}
where the coefficients are given by:
\begin{align}
I_1 &:= \frac{\E[\sum_{k=1}^{n(\delta)} |X_k|^p]}{(\E[\sum_{k=1}^{n(\delta)} |X_k|^2])^{p/2}}, \quad 
I_2 := \frac{\E[(\sum_{k=1}^{n(\delta)} |X_k|^2)^{p/2}]}{(\E[\sum_{k=1}^{n(\delta)} |X_k|^2])^{p/2}}, \quad
I_3 := \frac{\E[|\sum_{k=1}^{n(\delta)} X_k|^p] |\E Y_1|^p}{m_2(r)^{p/2}}.
\end{align}

\emph{Step 3: Bounding the Coefficients.}
We now evaluate the coefficients uniformly in $r$. By the strict concavity of $A$, the variance of the Gaussian increments over $[r, r+\delta]$ is bounded by $t[A(\frac{r+\delta}{t}) - A(\frac{r}{t})] \le \delta A'(\frac{r}{t}) \le \delta A'(0)$. 
\begin{itemize}
    \item \emph{Term $I_1$ (Contraction):} Evaluating the moments via the many-to-one lemma and utilizing the variance bound, we obtain
    \begin{align}
    I_1 \le \frac{\exp\big(\delta(1 + \frac{p^2}{2}\sigma^2 A'(0))\big)}{\exp\big(\frac{p}{2}\delta(1 + 2\sigma^2 A'(0))\big)} = \exp\Big( \delta(p/2 - 1)\big(p\sigma^2 A'(0) - 1\big) \Big).
    \end{align}
    Since $p > 2$ and we operate in the regime $p < (\sigma^2 A'(0))^{-1}$, the exponent is strictly negative. Thus, we can fix $\delta > 0$ sufficiently large (independent of $t$ and $r$) such that $\tilde{C}_p I_1 \le 1/2$.
    
    \item \emph{Term $I_2$ (Fractional Moment):} The sum $\sum_{k=1}^{n(\delta)} |X_k|^2 = \sum_{k=1}^{n(\delta)} \exp(2\sigma x_k)$ is exactly the partition function of a real CREM at time $\delta$ with inverse temperature $2\sigma$. The condition $p < (\sigma^2 A'(0))^{-1}$ implies $p/2 < (2\sigma^2 A'(0))^{-1}$. This places $2\sigma$ strictly in the regime where the $p/2$-th moment of the normalized real partition function is finite. Hence, $I_2 \le K_p < \infty$ uniformly in $r$.
    
    \item \emph{Term $I_3$ (Mean Contribution):} Since $|\E Y_1|^2 \le \E|Y_1|^2 = m_2(r+\delta)$, we have $|\E Y_1|^p / m_2(r)^{p/2} \le 1$. The remaining factor $\E[|\sum X_k|^p] / (\E\sum |X_k|^2)^{p/2}$ depends only on the local interval $\delta$ and is bounded uniformly.
\end{itemize}
To conclude, substituting these uniform bounds into \eqref{eq:ratio-recursion}, we obtain the recurrence $R(r) \le \frac{1}{2} R(r+\delta) + \tilde{C}_p(K_p + I_3)$. Iterating this backward along the sequence $r_j = t - j\delta$, starting from the base case $R(r_k) \le C'$ (where the remaining interval is of length $\le \delta$), proves that $R(r)$ is uniformly bounded by a constant $C_p$ depending only on $p, \sigma,$ and $A'(0)$.
\end{proof}

\begin{remark}[Role in CLT proofs]
\label{rem:moment-bound-CLT}
The above moment bound is a key ingredient for verifying the Lindeberg condition in the central limit theorems for the CREM partition function. In particular, for any $p>2$ with $p<(\sigma^2 A'(0))^{-1}$ and $p\le2+\eta_0$, the inequality
\begin{align}
\E|\XX(s)|^p \le C_p (\E|\XX(s)|^2)^{p/2}
\end{align}
implies uniform integrability of normalized summands. Consequently, for $\beta$ in the high-temperature strip $|\sigma|<\sqrt{\alpha_0/2}$ (with $\alpha_0=(A'(0))^{-1}$), the Lindeberg condition holds in Phase~E (intersected with the strip), and similarly in whole Phases~FE and~F after appropriate normalization. This ensures that the CLTs apply in Theorems~\ref{clt.B3} and~\ref{clt.B4}, and the CLT in the part of Phase~E in which the associated martingale is square-integrable, see Theorem~\ref{thm:CLT-E-epsilon}.
\end{remark}

Next, we prove that
$\sum_{k=1}^{n(\e t)} b_k(\e,t) \E \left[U^{(k)}(\e,t)\right]$ converges to zero as $t$
tends to infinity. This will imply that the rescaled partition function satisfies a CLT with mean zero.

\begin{lemma}\label{lem.centering}
Under the same assumptions as above, for all sufficiently small $\epsilon\in(0,\gamma)$,
\begin{align}
    \sum_{k=1}^{n(\epsilon t)} b_k(\epsilon,t) \E \left[U^{(k)}(\epsilon,t)\right] \underset{t \to \infty}{\Longrightarrow} 0.
\end{align}
\end{lemma}
\begin{proof}
Note first that
\begin{equation}\label{eq:mean-U}
\left|\E\left[U^{(k)}(\epsilon,t)\right]\right|= f(\beta)\exp\left(\frac{\gamma-\epsilon}{2}t-\frac{\sigma^2+\tau^2}{2}(A(\gamma)-A(\epsilon))t\right).
\end{equation}
This follows from the definition of $U^{(k)}$ and the many-to-one lemma:
\begin{align}
\bigl|\E[U^{(k)}(\epsilon,t)]\bigr| &= f(\beta)\,\eee^{-\sigma^2(A(\gamma)-A(\epsilon))t-(1-\frac{\gamma+\epsilon}{2})t-\frac{1}{2}(\sigma^2-\tau^2)(1-A(\gamma))t}\,\eee^{(1-\epsilon)t}\,\bigl|\E\left[\exp\left(\sigma X + i\tau Y\right)\right]\bigr| \nonumber\\
&= f(\beta)\,\eee^{-\sigma^2(A(\gamma)-A(\epsilon))t-(1-\frac{\gamma+\epsilon}{2})t-\frac{1}{2}(\sigma^2-\tau^2)(1-A(\gamma))t}\,\eee^{(1-\epsilon)t}\,\eee^{\frac{1}{2}(\sigma^2-\tau^2)(1-A(\epsilon))t} \nonumber\\
&= f(\beta)\exp\left(\frac{\gamma-\epsilon}{2}t - \frac{(\sigma^2+\tau^2)(A(\gamma)-A(\epsilon))t}{2}\right),
\end{align}
where $(X,Y)$ is bivariate Gaussian with $\Var X=\Var Y=t(1-A(\epsilon))$ and $\cov(X,Y)=\rho\, t(1-A(\epsilon))$. Recall $f(\beta)\le 1$.

Moreover, by the many-to-one lemma:
\begin{align}
\E\left[ \sum_{k=1}^{n(\epsilon t)} |b_k(\epsilon,t)|\right]
&=\E\left[ \sum_{k=1}^{n(\epsilon t)} \exp\left(\sigma x_k(\epsilon t)-\epsilon t/2-\sigma^2 A(\epsilon)t\right)\right]\nonumber\\
&= \exp\left(\epsilon t\right) \cdot \exp\left(\frac{\sigma^2 A(\epsilon)t}{2}\right) \cdot \exp\left(-\epsilon t/2-\sigma^2 A(\epsilon)t\right)\nonumber\\
&=\exp\left((\epsilon -\sigma^2 A(\epsilon))t/2\right).
\end{align}
Hence,
\begin{align}\label{cent.1}
 \E\left[\left|\sum_{k=1}^{n(\epsilon t)} b_k(\epsilon,t) \E \left[U^{(k)}(\epsilon,t)\right] \right|\right] 
&\leq
\left|\E\left[U^{(1)}(\epsilon,t)\right]\right|\,\E\left[\sum_{k=1}^{n(\epsilon t)} |b_k(\epsilon,t)|\right]\nonumber\\
&\leq
\exp\left(\frac{\gamma}{2}t-\frac{\sigma^2+\tau^2}{2}tA(\gamma)+\tau^2 A(\epsilon)t/2\right).
\end{align}
By the definition of $\gamma$ as the solution to $A'(\gamma) = 1/(\sigma^2+\tau^2)$ and the strict concavity of $A$ with $A(0)=0$, we have the strict inequality $A(\gamma) > \gamma A'(\gamma) = \gamma/(\sigma^2+\tau^2)$, hence $(\sigma^2+\tau^2)A(\gamma) > \gamma$.

(In Phase F, where $\gamma=1$, the inequality $(\sigma^2+\tau^2)A(1)=|\beta|^2>\alpha_1\ge 1$ holds directly, since concavity gives $A'(1)\le 1$.)
Choose $\epsilon \in(0,\gamma)$ such that $\tau^2A(\epsilon) < (\sigma^2+\tau^2)A(\gamma) - \gamma$. This is possible because $A(\epsilon)\to0$ as $\epsilon\downarrow0$ and $(\sigma^2+\tau^2)A(\gamma) > \gamma$. Then the exponent in \eqref{cent.1} is strictly negative, and the right-hand side converges to zero as $t \to \infty$. This implies the claim.
\end{proof}
Next, we prove Theorems~\ref{clt.B4} and~\ref{clt.B3}:
\begin{proof}[Proof of Theorems~\ref{clt.B4} and~\ref{clt.B3}]
Let $\epsilon\in(0,\gamma)$ be sufficiently small. We show that, as $t\to\infty$,
\begin{align}\label{final}
        \big(\Ree (N_{\t,\s})(t), \Imm (N_{\t,\s})(t)\big)\Rightarrow \mathcal{N}\left( 0, C(\beta)\widehat{\mathcal{M}}_{\sqrt{A'(0)}2\s,0}\left( \begin{array}{rr}
\frac{1}{2} & 0  \\
0 & \frac{1}{2} \\
\end{array}\right) \right)\,.
\end{align}
First, observe that 
\begin{align}
    \Ree (N_{\t,\s})(t)&= \sum_{k=1}^{n(\epsilon t)} \Ree b_k(\epsilon, t)  \Ree U^{(k)}(\e, t)- \sum_{k=1}^{n(\epsilon t)} \Imm b_k(\epsilon, t)  \Imm U^{(k)}(\e, t) ,\nonumber\\
     \Imm (N_{\t,\s})(t)&= \sum_{k=1}^{n(\epsilon t)} \Ree b_k(\epsilon, t)  \Imm U^{(k)}(\e, t)+ \sum_{k=1}^{n(\epsilon t)} \Imm b_k(\epsilon, t)  \Ree U^{(k)}(\e, t).
\end{align}
Note that $\{b_k(\e,t)\}_{k\geq 1}$ is $\mathcal{F}_{\e t}$ measurable and $U^{(k)}(\e, t),$ for $k\in \mathbb{N}$ are i.i.d. and independent of $\mathcal{F}_{\e t}$.
    For $k\in \mathbb{N}$, we write $(U^{1,(k)},U^{2,(k)})\equiv\big(\Ree(U^{(k)}), \Imm(U^{(k)})\big)$, as well as $(b^{(1)}_k(\e t), b^{(2)}_k(\e t))\equiv\big( \Ree(b_k(\e,t)),\Imm(b_k(\e,t))\big)$.
    By Proposition~\ref{prop.cov}, and since $\E[U^{(k)}(\e,t)]\to0$ by \eqref{eq:mean-U}, 
    \begin{align}\label{uuu}
       \lim\limits_{t\to \infty} \cov \big[U^{(k)}(\e,t)\big]=
       \left( \begin{array}{rr}
1/2 \,C(\beta) & 0  \\
0 & 1/2\, C(\beta)  \\
\end{array}\right)
    \end{align}
    and
    \begin{align}\label{bbb}
       \sum_{k=1}^{n(\e t)}b^{(i)}_k(\e, t)b^{(j)}_k (\e, t)\Rightarrow \left\{ \begin{array}{r}
1/2\, \widehat{\mathcal{M}}_{\sqrt{A'(0)}2\s,0}\quad,\mbox{ if } i=j\\
0 \quad,\mbox{ if } i\neq j
\end{array}\right..
    \end{align}
We apply Theorem~\ref{Thm.Lindeberg2} with $m=4$,
  $a^{(1)}_k=\lambda_1  b_k^{(1)}(\epsilon, t)$, $a^{(2)}_k=-\lambda_1  b_k^{(2)}(\epsilon, t)$, $a^{(3)}_k=\lambda_2  b_k^{(1)}(\epsilon, t)$ , $a^{(4)}_k=\lambda_2  b_k^{(2)}(\epsilon, t)$ and $S^{(1)}_k= U^{1,(k)}$, $S^{(2)}_k= U^{2,(k)}$, $S^{(3)}_k= U^{2,(k)}$, $S^{(4)}_k= U^{1,(k)}$, so that $\sum_{i,k}a^{(i)}_kS^{(i)}_k=\lambda_1 \Ree (N_{\t,\s})(t)+\lambda_2 \Imm (N_{\t,\s})(t)$. 
  Conditions \textbf{(Cov)} and \textbf{(Dist)} are satisfied by \eqref{uuu} and \eqref{bbb}; the convergence in \eqref{bbb} is joint, since by Lemma~\ref{lem.bk} all entries are determined by $\sum_k|b_k(\e,t)|^2$ up to terms vanishing in probability, and $\E[\sum_k|b_k(\e,t)|^2]=1$. 
  
  Condition \textbf{(Mean)} is a consequence of \eqref{cent.1} in the proof of Lemma~\ref{lem.centering}, and \textbf{(Lind)} is guaranteed by Lemma~\ref{lem.lindeberg}. Hence, we may apply Theorem~\ref{Thm.Lindeberg2} to obtain that
    \begin{align}
      \lambda_1 \Ree (N_{\t,\s})(t)+ \lambda_2 \Imm (N_{\t,\s})(t) 
\Rightarrow \mathcal{N}\left( 0,
        \frac{\lambda_1^2+\lambda_2^2}{2}  C(\beta)\, \widehat{\mathcal{M}}_{\sqrt{A'(0)}2\s,0}\right), 
    \end{align}
  for any $\lambda_1,\lambda_2\in\mathbb{R}$. This implies \eqref{final} and concludes the proof.

\end{proof}

\subsection{Conditional CLT in the high-temperature strip of Phase E}

Finally, we address the fluctuations in the high-temperature phase E. While the partition function is dominated by its expectation in this phase, the fluctuations around this expectation exhibit Gaussian behavior when conditioned on the environment of the early generations. We restrict our attention to the strip where the associated martingale is square-integrable.

\begin{theorem}[Conditional CLT in Phase E]\label{thm:CLT-E-epsilon}
Let $A$ satisfy Assumption~\ref{weak}. Let $\rho\in[-1,1]$ and
$\beta=\sigma+i\tau\in E$ with $\tau\neq0$ and $|\sigma|<\sqrt{\alpha_0/2}$,
$\alpha_0=(A'(0))^{-1}$ (equivalently, $|\beta|^2<\alpha_0$,
$|\sigma|<\sqrt{\alpha_0/2}$, $\tau\ne0$). Fix $\epsilon\in(0,1)$ and set
\[
\Sigma_{t,\epsilon}^2:=C_E(\beta)
 \exp\{2(1-\epsilon)t+(\sigma^2-\tau^2)(1-A(\epsilon))t\}
 \exp\{\epsilon t+2\sigma^2tA(\epsilon)\},
\]
where $C_E(\beta)=C_E(\beta,\epsilon):=
\frac{K}{1-A'(\epsilon)(\sigma^2+\tau^2)}-1>0$.
Then, as $t\to\infty$,
\[
\frac{\XX_{\beta,\rho}(t)-\mathbb E[\XX_{\beta,\rho}(t)\mid\mathcal F_{\epsilon t}]}
{\Sigma_{t,\epsilon}}
\Longrightarrow \mathcal N_{\mathbb C}\bigl(0,\widehat{\mathcal{M}}_{2\sigma a_b,0}\bigr),
\]
where
\[
\widehat{\mathcal{M}}_{2\sigma a_b,0}=\lim_{t\to\infty}\sum_{k=1}^{n(\epsilon t)}
\exp\{2\sigma x_k(\epsilon t)-\epsilon t-2\sigma^2tA(\epsilon)\}
\quad\text{in probability.}
\]
In particular, the limit does not depend on $\epsilon$.
\end{theorem}

\begin{proof}
Let $Y^{(k)}$ be the partition function of the subtree issued from particle $k$
at time $\epsilon t$, let $w:=\sigma^2-\tau^2+2i\rho\sigma\tau$, and
\[
m_t:=\mathbb E[Y^{(k)}]=\exp\{(1-\epsilon)t+\tfrac12 w(1-A(\epsilon))t\},
\quad \theta_t:=m_t/|m_t| .
\]
With $b_k(\epsilon,t)$ from \eqref{eq_U}, define
\[
U^{(k)}:=\frac{Y^{(k)}-m_t}{\sqrt{C_E(\beta)}\,m_t},\qquad
\tilde b_k:=\theta_t\,b_k(\epsilon,t).
\]
Then $\mathbb E[U^{(k)}]=0$, so (Mean) holds trivially, and
\[
\frac{\XX_{\beta,\rho}(t)-\mathbb E[\XX_{\beta,\rho}(t)\mid\mathcal F_{\epsilon t}]}
{\Sigma_{t,\epsilon}}=\sum_{k=1}^{n(\epsilon t)}\tilde b_k U^{(k)} .
\]
Setting $c_t(s):=t(A(\epsilon+s/t)-A(\epsilon))$, by the
many-to-two lemma,
\begin{align*}
\frac{\mathbb E|Y^{(k)}|^2}{|m_t|^2}
&=K\int_0^{(1-\epsilon)t}e^{-s+|\beta|^2c_t(s)}\,\dd s
 +e^{-(1-\epsilon)t+|\beta|^2(1-A(\epsilon))t},\\
\frac{\mathbb E[(Y^{(k)})^2]}{m_t^2}
&=K\int_0^{(1-\epsilon)t}e^{-s+wc_t(s)}\,\dd s
 +e^{-(1-\epsilon)t+w(1-A(\epsilon))t}.
\end{align*}
By concavity $0\le c_t(s)\le A'(\epsilon)s$, and $c_t(s)\to A'(\epsilon)s$.
Since $\operatorname{Re}w\le|\beta|^2$ and $|\beta|^2A'(\epsilon)<1$, dominated
convergence applies and the last terms vanish. Hence
\[
\mathbb E|U^{(k)}|^2\to1,\qquad
\mathbb E[(U^{(k)})^2]\to\kappa:=\frac1{C_E(\beta)}
\Bigl(\frac{K}{1-A'(\epsilon)w}-1\Bigr).
\]
Thus the covariance matrix of $(\operatorname{Re}U^{(k)},\operatorname{Im}U^{(k)})$
converges to
\[
\frac12\begin{pmatrix}1+\operatorname{Re}\kappa&\operatorname{Im}\kappa\\
\operatorname{Im}\kappa&1-\operatorname{Re}\kappa\end{pmatrix}.
\]
Since $|\theta_t|=1$, Lemma \ref{lem.bk}, whose proof applies for
every $\epsilon\in(0,1)$ when $\tau\ne0$ and $|\sigma|<\sqrt{\alpha_0/2}$, gives
$\sum_k|\tilde b_k|^2\to\widehat{\mathcal{M}}:=\widehat{\mathcal{M}}_{2\sigma a_b,0}$ and
$\sum_k\tilde b_k^2\to0$ in probability. Hence $\sum_k(\operatorname{Re}\tilde b_k)^2$
and $\sum_k(\operatorname{Im}\tilde b_k)^2$ converge to $\frac12\widehat{\mathcal{M}}$, and
$\sum_k\operatorname{Re}\tilde b_k\operatorname{Im}\tilde b_k\to0$.

To check the Lindeberg condition, using Lemma~\ref{lem:moment-bound-inductive} and the bound
$\mathbb E|Y^{(k)}|^2\le C|m_t|^2$, we get $\sup_t\mathbb E|U^{(k)}|^p<\infty$ for some
$p>2$. Together with Lemma~\ref{lem.X} this gives (Lind), as in Lemma~\ref{lem.lindeberg}.

To conclude, we apply Theorem \ref{Thm.Lindeberg2} as in the proof of Theorems~\ref{clt.B4} and \ref{clt.B3}. For
$\lambda_1,\lambda_2\in\mathbb R$, the limiting conditional variance of
$\lambda_1\operatorname{Re}+\lambda_2\operatorname{Im}$ of the sum is
\[
\tfrac12\widehat{\mathcal{M}}\Bigl[(\lambda_1^2+\lambda_2^2)
\bigl(\tfrac{1+\operatorname{Re}\kappa}2+\tfrac{1-\operatorname{Re}\kappa}2\bigr)
+\lambda_1\lambda_2(\operatorname{Im}\kappa-\operatorname{Im}\kappa)\Bigr]
=\tfrac12(\lambda_1^2+\lambda_2^2)\widehat{\mathcal{M}} .
\]
The claim follows.
\end{proof}

\section{Phase E: Fluctuation of the partition function}
\label{sec:phase-e}
In this section, we analyze the behavior of the partition function in Phase~$E$, defined in \eqref{eq:phases}. The principal result in this phase is Theorem~\ref{phaseB1}.
\subsection{Proof of Theorem~\ref{phaseB1}}
A first step  in the proof of Theorem~\ref{phaseB1} is the following proposition.

\begin{proposition}\label{Prop.B1.1}
For any $\delta>0$ and $\epsilon>0$, there exists $r_0>0$ such that for all $r\ge r_0$ and all $t>0$ sufficiently large,
\begin{equation}
\P\left\{\bigl| \XX_{\beta,\rho}(t)-\E\!\left[\XX_{\beta,\rho}(t)\mid\FF_r\right]\bigr|
\ge \delta\,\exp\!\left(t\left(1+\frac{\sigma^2-\tau^2}{2}\right)\right)\right\}
\le \epsilon.
\end{equation}
\end{proposition}

We start with proving that the conditional expectation of $\XX_{\beta,\rho}(t)$ on $\FF_r$ is close to
\begin{align}
    \eee^{t\left(1+i\rho\s\t+\frac{\s^2-\t^2}{2}\right)}\MM_{ a_b\s, a_b\t}(r).
\end{align}

\begin{lemma}\label{Lem.B1.2}
Let  $(a_b \tilde x_k(r))_{k\leq n(r)}$ and $(x_k(r))_{k\leq n(r)}$ be coupled as described in Theorem~\ref{thm.comp} and let $\widehat\MM_{ a_b\s, a_b\t}(r)$ be the corresponding coupled realization of $\MM_{ a_b\s, a_b\t}(r)$ . For any $\delta>0$ and $\e>0$, there exists $r_0$ such that for all $r\geq r_0$ and all $t$ sufficiently large,
\begin{align}
\Eq(B1.6)
\P\left\{\left|\eee^{-t\left(1 +i\rho\sigma\tau+\frac{\s^2-\t^2}{2}\right)}\E\left[\XX_{\beta,\rho}(t) \mid \FF_{r}\right]-\widehat\MM_{ a_b\s, a_b\t}(r)\right|>\delta \right\}<\e.
\end{align}
\end{lemma}

Modulo the proofs of Proposition \ref{Prop.B1.1} and Lemma \ref{Lem.B1.2}, which are postponed to the next subsection, we are in a position to prove Theorem~\ref{phaseB1}.
\begin{proof}[Proof of Theorem~\ref{phaseB1}]
This follows immediately from Proposition \ref{Prop.B1.1} and Lemma \ref{Lem.B1.2}.  
\end{proof}
 \begin{remark}To only prove convergence in law, it suffices to use the following lemma instead of Lemma \ref{Lem.B1.2}.  
 \end{remark}
\begin{lemma}\label{Lem.B1.2dist} Let $\beta=\s+i\t\in E$. Then,
$\eee^{-t\left(1+i\rho\sigma\tau+\frac{\s^2-\t^2}{2}\right)}\E\left[\XX_{\beta,\rho}(t) \mid \FF_r\right]$ converges in distribution to $\MM_{ a_b\s, a_b\t}(r)$, as $t\to\infty$.
\end{lemma}
\begin{proof}
Note that the covariance function of $(x_k(r))_{k\leq n(r)}$ converges as $t\to \infty$ to the one of $(a_b \tilde x_k(r))_{k\leq n(r)}$, where $(\tilde x_k(r))_{k\leq n(r)}$ are distributed as particles of a standard branching Brownian motion. The claim then follows from the continuous mapping theorem. 
\end{proof}
A direct consequence of Proposition \ref{Prop.B1.1} and Lemma \ref{Lem.B1.2dist} is the following.
\begin{corollary}\label{phaseB1.1}
Let $\beta =\s+i\t$ with $\beta\in E, $ and $\rho\in[-1,1]$. Then, as $t\to \infty,$
\begin{align}
\eee^{-t\left(1+i\rho\s\t+\frac{\s^2-\t^2}{2}\right)}\XX_{\b,\rho}(t) \Rightarrow \mathcal{M}_{ a_b\s, a_b\t},
\end{align}
where convergence is in law.
\end{corollary}

\subsection{Proof of Proposition \ref{Prop.B1.1} and Lemma \ref{Lem.B1.2}}

We first prove Proposition \ref{Prop.B1.1} and then Lemma \ref{Lem.B1.2}.

\begin{proof}[Proof of Proposition~\ref{Prop.B1.1}]
Recall that $A'(0)=a_b^2$. By the concavity of $A$ and $A(0)=0$, for all $0\le s\le s+h\le t$,
\begin{equation}\label{eq:Lp-V}
tA(s/t)\le a_b^2 s, \qquad t\bigl(A((s+h)/t)-A(s/t)\bigr)\le a_b^2 h .
\end{equation}
By the many-to-one lemma, $\E[\XX_{\beta,\rho}(t)]=\exp\bigl\{t\bigl(1+\frac{\sigma^2-\tau^2}{2}+i\rho\sigma\tau\bigr)\bigr\}$. For $0\le s\le t$, define the normalized conditional expectation
\begin{align}
M_s&:=\frac{\E[\XX_{\beta,\rho}(t)\mid\FF_s]}{\E[\XX_{\beta,\rho}(t)]}\nonumber\\
&\phantom{:}=\sum_{k=1}^{n(s)}\exp\Bigl\{\sigma x_k(s)+i\tau y_k(s)-s-\Bigl(\frac{\sigma^2-\tau^2}{2}+i\rho\sigma\tau\Bigr)tA(s/t)\Bigr\},
\end{align}
where the second equality follows from the branching property at time $s$ and the many-to-one lemma on $[s,t]$. Since $|\E[\XX_{\beta,\rho}(t)]|=\exp\bigl\{t\bigl(1+\frac{\sigma^2-\tau^2}{2}\bigr)\bigr\}$ and $M_t=\XX_{\beta,\rho}(t)/\E[\XX_{\beta,\rho}(t)]$, we have to show that $\P\{|M_t-M_r|\ge\delta\}\le\epsilon$ for all $r\geq r_0$ and all $t\geq r$.

Let $0\le h\le1$ and $0\le s\le t-h$. By the branching property at time $s$,
\begin{equation}
M_{s+h}-M_s=\sum_{k=1}^{n(s)}\exp\Bigl\{\sigma x_k(s)+i\tau y_k(s)-s-\Bigl(\frac{\sigma^2-\tau^2}{2}+i\rho\sigma\tau\Bigr)tA(s/t)\Bigr\}\,(Y_k-1),
\end{equation}
where, conditionally on $\FF_s$, the random variables $Y_k$ are i.i.d.\ with $\E[Y_k]=1$ and
\begin{equation}
Y_k\laweq\sum_{l=1}^{n(h)}\exp\Bigl\{\sigma x'_l+i\tau y'_l-h-\Bigl(\frac{\sigma^2-\tau^2}{2}+i\rho\sigma\tau\Bigr)t\bigl(A((s+h)/t)-A(s/t)\bigr)\Bigr\}.
\end{equation}
Here, conditionally on the tree, $x_l'$ and $y_l'$ are centered Gaussians with variance $t\bigl(A((s+h)/t)-A(s/t)\bigr)$ and correlation $\rho$. By the Cauchy--Schwarz inequality,
\begin{equation}
|Y_k|^2\le n(h)\sum_{l=1}^{n(h)}\exp\Bigl\{2\sigma x'_l-2h-(\sigma^2-\tau^2)\,t\bigl(A((s+h)/t)-A(s/t)\bigr)\Bigr\}.
\end{equation}
Taking expectations conditionally on the tree first (so each $x_l'$ contributes $\exp\bigl\{2\sigma^2 t(A((s+h)/t)-A(s/t))\bigr\}$) and then using \eqref{eq:Lp-V} together with $h\le1$ and $p_0=0$, we obtain
\begin{align}
\E|Y_k|^2
&\le \E\bigl[n(h)^2\bigr]\,\exp\Bigl\{-2h+(\sigma^2+\tau^2)\,t\bigl(A((s+h)/t)-A(s/t)\bigr)\Bigr\}\nonumber\\
&\le \E\bigl[n(1)^2\bigr]\,\eee^{(\sigma^2+\tau^2)a_b^2}<\infty ,
\end{align}
which is finite since $K<\infty$. In particular, for any $p\in(1,2]$, Jensen's inequality gives $\E|Y_k-1|^p\le (\E|Y_k-1|^2)^{p/2}\le (\E|Y_k|^2)^{p/2}$, which is bounded by a finite constant independent of $s$, $h$, and $t$.

We next choose $p\in(1,2]$ such that
\begin{equation}\label{eq:Lp-theta}
c_0:=(p-1)-\frac{a_b^2}{2}\bigl(p(p-1)\sigma^2+p\tau^2\bigr)>0.
\end{equation}
Recalling $\alpha_0=a_b^{-2}$, the condition $c_0>0$ is equivalent to
\begin{equation}\label{eq:Lp-p-cond}
p\sigma^2+\frac{p}{p-1}\tau^2<2\alpha_0 .
\end{equation}
Since $\beta\in E$, such a $p\in(1,2]$ always exists: if $\sigma^2+\tau^2<\alpha_0$, we take $p=2$, for which the left-hand side of \eqref{eq:Lp-p-cond} is $2(\sigma^2+\tau^2)<2\alpha_0$. Otherwise, $\beta\in E$ implies $|\sigma|+|\tau|<\sqrt{2\alpha_0}$ and $|\sigma|\ge\sqrt{\alpha_0/2}$, so that $|\tau|<\sqrt{2\alpha_0}-|\sigma|\le|\sigma|$. If $\tau\ne0$, we take $p:=1+|\tau|/|\sigma|\in(1,2)$, for which the left-hand side of \eqref{eq:Lp-p-cond} equals $(|\sigma|+|\tau|)^2<2\alpha_0$. If $\tau=0$, then $\sigma^2<2\alpha_0$, so any $p\in(1,2]$ sufficiently close to $1$ satisfies \eqref{eq:Lp-p-cond}.

Applying the von Bahr--Esseen inequality conditionally on $\FF_s$ (separately to the real and imaginary parts) and using the uniform bound on $\E|Y_k-1|^p$, there is a constant $c<\infty$, independent of $s$, $h$, and $t$, such that
\begin{align}
\E|M_{s+h}-M_s|^p
&\le c\,\E\Biggl[\sum_{k=1}^{n(s)}\exp\Bigl\{p\sigma x_k(s)-ps-\frac{p}{2}(\sigma^2-\tau^2)tA(s/t)\Bigr\}\Biggr]\nonumber\\
&= c\,\eee^{s}\exp\Bigl\{\frac{p^2}{2}\sigma^2 tA(s/t)-ps-\frac{p}{2}(\sigma^2-\tau^2)tA(s/t)\Bigr\}\nonumber\\
&= c\,\exp\Bigl\{-(p-1)s+\frac{tA(s/t)}{2}\bigl(p(p-1)\sigma^2+p\tau^2\bigr)\Bigr\}
\le c\,\eee^{-c_0 s},
\end{align}
where the first equality uses the many-to-one lemma and the last inequality uses \eqref{eq:Lp-V} and \eqref{eq:Lp-theta}.

Telescoping $M_t-M_r$ along the times $(r+j)\wedge t$, $j\ge0$, Minkowski's inequality yields
\begin{align}
\bigl(\E|M_t-M_r|^p\bigr)^{1/p}
&\le \sum_{j=0}^{\lceil t-r\rceil-1}\bigl(\E|M_{(r+j+1)\wedge t}-M_{(r+j)\wedge t}|^p\bigr)^{1/p}\nonumber\\
&\le c^{1/p}\sum_{j=0}^{\infty}\eee^{-c_0(r+j)/p}
= c'\,\eee^{-c_0 r/p},
\end{align}
with $c':=c^{1/p}(1-\eee^{-c_0/p})^{-1}<\infty$ independent of $r$ and $t$. By Markov's inequality,
\begin{equation}
\P\{|M_t-M_r|\ge\delta\}\le\delta^{-p}\E|M_t-M_r|^p\le\delta^{-p}(c')^p\eee^{-c_0 r},
\end{equation}
which is at most $\epsilon$ for all $r\ge r_0$ and all $t\ge r$ once $r_0$ is chosen sufficiently large.
\end{proof}

\begin{proof}[Proof of Lemma \ref{Lem.B1.2}]
By Chebyshev's inequality, the probability in \eqref{B1.6} is bounded from above by $\delta^{-2}$ times
\begin{align}
\label{almost.mart}
&\E\Big[\eee^{-2r}\sum_{k,k'\leq n(r)}
\big(\eee^{-(\s^2-\t^2)tA(r/t)}e^{\s x_k(r) +i\tau y_k(r)+\s x_{k'}(r)-i\tau y_{k'}(r)} \nonumber\\
&\qquad\qquad\qquad- \eee^{-\frac{\s^2-\t^2}{2}(tA(r/t)+ a_b^2 r)}\eee^{\s  a_b\tilde x_k(r)+i\t  a_b\tilde y_{k}(r)+\s x_{k'}(r)-i\t y_{k'}(r)}
\nonumber\\
&\qquad\qquad\qquad
-\eee^{ -\frac{\s^2-\t^2}{2}(tA(r/t)+ a_b^2 r)}\eee^{\s  a_b\tilde x_{k'}(r)-i\t  a_b\tilde y_{k'}(r)+\s x_{k}(r)+i\t y_{k}(r)}\nonumber\\
&\qquad\qquad\qquad+ \eee^{ -(\s^2-\t^2) a_b^2r}
\eee^{\s a_b\tilde x_k(r)+i\t a_b\tilde y_k(r)+\s a_b \tilde x_{k'}(r)-i\t a_b \tilde y_{k'}(r)}\big)\Big].    \end{align}
In what follows, we demonstrate that the expectations of the four summands coincide up to a sign change. First, observe that the two summands with negative signs are complex conjugates of each other, thus their sum is real, and the remaining terms are also real-valued. Consequently, there is no need to consider imaginary parts as they cancel out. Next, using that $A$ is twice differentiable at zero, a Taylor expansion yields
\begin{equation}\label{mar.6}
tA(s/t)=a_b^2 s + O\big(s^2/t\big),
\end{equation}
uniformly for $s\le r$. In particular, all prefactors in \eqref{almost.mart} are of the form
\begin{equation}
\exp\big\{-(\sigma^2-\tau^2)a_b^2 r + O(r^2/t)\big\},
\end{equation}
and hence coincide asymptotically as $t\to\infty$. The same holds for the phase factors $\eee^{\pm i\rho\sigma\tau(tA(r/t)-a_b^2r)}=1+O(r^2/t)$ of the two mixed summands, which we have suppressed in \eqref{almost.mart}.
It remains to compare the expectations of the exponential terms. Consider for instance
\begin{align}\label{mar.1}
\E\Bigg[
\sum_{k,k'\le n(r)}
\exp\big\{\sigma a_b\tilde x_k(r)+i\tau a_b\tilde y_k(r)
+\sigma x_{k'}(r)-i\tau y_{k'}(r)\big\}
\Bigg].
\end{align}
Using the decomposition $y=\rho x+\sqrt{1-\rho^2}\,z$, this becomes
\begin{align}
\E\Bigg[
\sum_{k,k'}
\exp\big\{(\sigma+i\rho\tau)a_b\tilde x_k
+(\sigma-i\rho\tau)x_{k'}\big\}
\exp\big\{i\sqrt{1-\rho^2}\tau(a_b\tilde z_k-z_{k'})\big\}
\Bigg].
\end{align}
Let $d=d(x_k,x_{k'})$ be their branching time. By Theorem~\ref{thm.comp}, conditionally on the tree, the Gaussian terms factorise over $[0,d]$ and $[d,r]$. For the $z$-variables we obtain
\begin{align}\label{mar.2}
\E\Big[\exp\{i\sqrt{1-\rho^2}\tau(a_b\tilde z_k-z_{k'})&\}\Big]
=
\exp\Big\{-\tfrac{1-\rho^2}{2}\tau^2\int_0^d\big(\sqrt{A'(s/t)}-a_b\big)^2\dd s\Big\}
\\
&\quad\times
\exp\Big\{-\tfrac{1-\rho^2}{2}\tau^2\big(tA(r/t)-tA(d/t)+a_b^2(r-d)\big)\Big\}.\nonumber
\end{align}
Similarly, the $x$-terms give that $\E\Big[
\exp\{(\sigma+i\rho\tau)a_b\tilde x_k
+(\sigma-i\rho\tau)x_{k'}\}
\Big]$ is equal to
\begin{align}\label{mar.3}
\exp\Big\{&\tfrac12\int_0^d\big((\sigma+i\rho\tau)a_b
+(\sigma-i\rho\tau)\sqrt{A'(s/t)}\big)^2\dd s\Big\}
\nonumber\\
&\quad\times
\exp\Big\{\tfrac{(\sigma+i\rho\tau)^2}{2}a_b^2(r-d)+\tfrac{(\sigma-i\rho\tau)^2}{2}\big(tA(r/t)-tA(d/t)\big)\Big\}.
\end{align}
Using \eqref{mar.6} and $A\in C^2([0,1])$ with $A'(0)=a_b^2>0$, we have, uniformly for $s\le r$,
\[
\sqrt{A'(s/t)}=a_b+O(r/t),
\quad
tA(r/t)-tA(d/t)=a_b^2(r-d)+O(r^2/t).
\]
Substituting into \eqref{mar.2} and \eqref{mar.3}, the expressions coincide, up to a factor $\exp\{O(r^2/t)\}$, with the corresponding expectations where all variables are replaced by their $a_b$-scaled versions.
Thus,
\begin{align}\label{mar.7}
&\E\big[\exp\{i\sqrt{1-\rho^2}\tau(a_b\tilde z_k-z_{k'})\}\big]
=
\E\big[\exp\{i\sqrt{1-\rho^2}\tau(a_b\tilde z_k-a_b\tilde z_{k'})\}\big]
\big(1+o(1)\big),
\\
\label{mar.8}
&\E\big[\exp\{(\sigma+i\rho\tau)a_b\tilde x_k+(\sigma-i\rho\tau)x_{k'}\}\big]\nonumber\\&\qquad\qquad\qquad\qquad
=
\E\big[\exp\{(\sigma+i\rho\tau)a_b\tilde x_k+(\sigma-i\rho\tau)a_b\tilde x_{k'}\}\big]
\big(1+o(1)\big).
\end{align}
The same argument applies to the other mixed terms. Consequently, the first and third summands in \eqref{almost.mart} coincide up to sign, as do the second and fourth. Since they enter with opposite signs, they cancel asymptotically.

This, together with the observation made above that we do not need to take care of the imaginary parts, and as $\eee^{O(r^2/t)}$ converges to one as $t$ tends to infinity, implies the desired result.
\end{proof}

\paragraph{Statement on AI usage.} We used Opus 5.5 and Opus 5.6 for proofreading and to check the text for grammatical, notational and stylistic inconsistencies.
AI tools were not used to develop mathematical ideas or in the writing of the first draft. During the proofreading Claude suggested a way to prove Proposition \ref{Prop.B1.1} without a truncation argument (as first developed by the authors). The authors reviewed this suggestion and decided to use it as it avoids an upper envelope for the particle location.
All suggested changes were reviewed by the authors, who take full responsibility for the content of the paper.

\bibliographystyle{plainurl}
\bibliography{complexcrem-ref-checked}

\begin{thebibliography}{10}

\bibitem{AdhikariBrennecke2020QuantumSK}
Arka Adhikari and Christian Brennecke.
\newblock Free energy of the quantum {S}herrington--{K}irkpatrick spin-glass
  model with transverse field.
\newblock {\em J. Math. Phys.}, 61(8):083302, 2020.
\newblock \href {https://doi.org/10.1063/5.0009291}
  {\path{doi:10.1063/5.0009291}}.

\bibitem{quantum_walks_2024}
Andris Ambainis.
\newblock Quantum walks and their algorithmic applications.
\newblock {\em Int. J. Quantum Inf.}, 1(4):507--518, 2003.
\newblock \href {https://doi.org/10.1142/S0219749903000383}
  {\path{doi:10.1142/S0219749903000383}}.

\bibitem{yang_lee_nonequilibrium_2000}
Peter~F. Arndt.
\newblock {Y}ang--{L}ee theory for a nonequilibrium phase transition.
\newblock {\em Phys. Rev. Lett.}, 84(5):814--817, 2000.
\newblock \href {https://doi.org/10.1103/PhysRevLett.84.814}
  {\path{doi:10.1103/PhysRevLett.84.814}}.

\bibitem{Bailey_2022}
E.~C. Bailey and J.~P. Keating.
\newblock Maxima of log-correlated fields: some recent developments.
\newblock {\em J. Phys. A: Math. Theor.}, 55(5):053001, 2022.
\newblock \href {https://doi.org/10.1088/1751-8121/ac4394}
  {\path{doi:10.1088/1751-8121/ac4394}}.

\bibitem{bena2005statistical}
Ioana Bena, Michel Droz, and Adam Lipowski.
\newblock Statistical mechanics of equilibrium and nonequilibrium phase
  transitions: the {Y}ang--{L}ee formalism.
\newblock {\em Int. J. Mod. Phys. B}, 19(29):4269--4329, 2005.
\newblock \href {https://doi.org/10.1142/S0217979205032759}
  {\path{doi:10.1142/S0217979205032759}}.

\bibitem{bencs2026zeros}
Ferenc Bencs, Brice Huang, Daniel~Z. Lee, Kuikui Liu, and Guus Regts.
\newblock On zeros and algorithms for disordered systems: mean-field spin
  glasses.
\newblock In {\em Proc. 58th Annu. ACM Symp. Theory Comput. (STOC '26)}, pages
  508--517. ACM, 2026.
\newblock \href {https://doi.org/10.1145/3798129.3800769}
  {\path{doi:10.1145/3798129.3800769}}.

\bibitem{keating_quantum_chaos}
Paul Bourgade and Jonathan~P. Keating.
\newblock Quantum chaos, random matrix theory, and the {R}iemann
  $\zeta$-function.
\newblock In Bertrand Duplantier, St\'ephane Nonnenmacher, and Vincent
  Rivasseau, editors, {\em Chaos: Poincar\'e Seminar 2010}, volume~66 of {\em
  Progress in Mathematical Physics}, pages 125--168. Birkh\"auser, Basel, 2013.
\newblock \href {https://doi.org/10.1007/978-3-0348-0697-8_4}
  {\path{doi:10.1007/978-3-0348-0697-8_4}}.

\bibitem{cook1990lyapunov}
J.~Cook and B.~Derrida.
\newblock Lyapunov exponents of large, sparse random matrices and the problem
  of directed polymers with complex random weights.
\newblock {\em J. Stat. Phys.}, 61(5--6):961--986, 1990.
\newblock \href {https://doi.org/10.1007/BF01014363}
  {\path{doi:10.1007/BF01014363}}.

\bibitem{Derrida_zeros}
B.~Derrida.
\newblock The zeroes of the partition function of the random energy model.
\newblock {\em Physica A}, 177(1--3):31--37, 1991.
\newblock \href {https://doi.org/10.1016/0378-4371(91)90130-5}
  {\path{doi:10.1016/0378-4371(91)90130-5}}.

\bibitem{DerridaEvansSpeer1993}
B.~Derrida, M.~R. Evans, and E.~R. Speer.
\newblock Mean field theory of directed polymers with random complex weights.
\newblock {\em Commun. Math. Phys.}, 156(2):221--244, 1993.
\newblock \href {https://doi.org/10.1007/BF02098482}
  {\path{doi:10.1007/BF02098482}}.

\bibitem{fels2023phase}
Maximilian Fels, Lisa Hartung, and Anton Klimovsky.
\newblock The phase diagram of the complex continuous random energy model: the
  weak correlation regime.
\newblock arXiv:2304.03574, 2023.
\newblock \href {https://doi.org/10.48550/arXiv.2304.03574}
  {\path{doi:10.48550/arXiv.2304.03574}}.

\bibitem{freezing_transition_2012}
Yan~V. Fyodorov, Ghaith~A. Hiary, and Jonathan~P. Keating.
\newblock Freezing transition, characteristic polynomials of random matrices,
  and the {R}iemann zeta function.
\newblock {\em Phys. Rev. Lett.}, 108(17):170601, 2012.
\newblock \href {https://doi.org/10.1103/PhysRevLett.108.170601}
  {\path{doi:10.1103/PhysRevLett.108.170601}}.

\bibitem{HairerShen2016}
Martin Hairer and Hao Shen.
\newblock The dynamical sine-{G}ordon model.
\newblock {\em Commun. Math. Phys.}, 341(3):933--989, 2016.
\newblock \href {https://doi.org/10.1007/s00220-015-2525-3}
  {\path{doi:10.1007/s00220-015-2525-3}}.

\bibitem{HK15}
Lisa Hartung and Anton Klimovsky.
\newblock The glassy phase of the complex branching {B}rownian motion energy
  model.
\newblock {\em Electron. Commun. Probab.}, 20:Paper No. 78, 1--15, 2015.
\newblock \href {https://doi.org/10.1214/ECP.v20-4360}
  {\path{doi:10.1214/ECP.v20-4360}}.

\bibitem{hartklim18}
Lisa Hartung and Anton Klimovsky.
\newblock The phase diagram of the complex branching {B}rownian motion energy
  model.
\newblock {\em Electron. J. Probab.}, 23:Paper No. 127, 1--27, 2018.
\newblock \href {https://doi.org/10.1214/18-EJP245}
  {\path{doi:10.1214/18-EJP245}}.

\bibitem{JunnilaSaksmanWebb2020}
Janne Junnila, Eero Saksman, and Christian Webb.
\newblock Imaginary multiplicative chaos: moments, regularity and connections
  to the {I}sing model.
\newblock {\em Ann. Appl. Probab.}, 30(5):2099--2164, 2020.
\newblock \href {https://doi.org/10.1214/19-AAP1553}
  {\path{doi:10.1214/19-AAP1553}}.

\bibitem{KaKli14}
Zakhar Kabluchko and Anton Klimovsky.
\newblock Complex random energy model: zeros and fluctuations.
\newblock {\em Probab. Theory Relat. Fields}, 158(1--2):159--196, 2014.
\newblock \href {https://doi.org/10.1007/s00440-013-0480-5}
  {\path{doi:10.1007/s00440-013-0480-5}}.

\bibitem{KaKli14_G}
Zakhar Kabluchko and Anton Klimovsky.
\newblock Generalized random energy model at complex temperatures.
\newblock arXiv:1402.2142, 2014.
\newblock \href {https://doi.org/10.48550/arXiv.1402.2142}
  {\path{doi:10.48550/arXiv.1402.2142}}.

\bibitem{Knauf1999-vq}
Andreas Knauf.
\newblock Number theory, dynamical systems and statistical mechanics.
\newblock {\em Rev. Math. Phys.}, 11(8):1027--1060, 1999.
\newblock \href {https://doi.org/10.1142/S0129055X99000325}
  {\path{doi:10.1142/S0129055X99000325}}.

\bibitem{Lacoin2023convergence}
Hubert Lacoin.
\newblock Convergence for complex {G}aussian multiplicative chaos on phase
  boundaries.
\newblock {\em Probab. Math. Phys.}, 5(2):491--544, 2024.
\newblock \href {https://doi.org/10.2140/pmp.2024.5.491}
  {\path{doi:10.2140/pmp.2024.5.491}}.

\bibitem{LRV15}
Hubert Lacoin, R\'emi Rhodes, and Vincent Vargas.
\newblock Complex {G}aussian multiplicative chaos.
\newblock {\em Commun. Math. Phys.}, 337(2):569--632, 2015.
\newblock \href {https://doi.org/10.1007/s00220-015-2362-4}
  {\path{doi:10.1007/s00220-015-2362-4}}.

\bibitem{LY52}
T.~D. Lee and C.~N. Yang.
\newblock Statistical theory of equations of state and phase transitions. {II}.
  {L}attice gas and {I}sing model.
\newblock {\em Phys. Rev.}, 87(3):410--419, 1952.
\newblock \href {https://doi.org/10.1103/PhysRev.87.410}
  {\path{doi:10.1103/PhysRev.87.410}}.

\bibitem{yang_lee_quantum_2025}
Hongchao Li.
\newblock {Y}ang--{L}ee zeros in quantum phase transitions: an entanglement
  perspective.
\newblock {\em Phys. Rev. B}, 111(4):045139, 2025.
\newblock \href {https://doi.org/10.1103/PhysRevB.111.045139}
  {\path{doi:10.1103/PhysRevB.111.045139}}.

\bibitem{MRRV_glassyphase}
Thomas Madaule, R\'emi Rhodes, and Vincent Vargas.
\newblock The glassy phase of complex branching {B}rownian motion.
\newblock {\em Commun. Math. Phys.}, 334(3):1157--1187, 2015.
\newblock \href {https://doi.org/10.1007/s00220-014-2257-9}
  {\path{doi:10.1007/s00220-014-2257-9}}.

\bibitem{ManaiWarzel2022GREM}
Chokri Manai and Simone Warzel.
\newblock Generalized random energy models in a transversal magnetic field:
  free energy and phase diagrams.
\newblock {\em Probab. Math. Phys.}, 3(2):215--245, 2022.
\newblock \href {https://doi.org/10.2140/pmp.2022.3.215}
  {\path{doi:10.2140/pmp.2022.3.215}}.

\bibitem{quantum_rem_spectral_2022}
Chokri Manai and Simone Warzel.
\newblock Spectral analysis of the quantum random energy model.
\newblock {\em Commun. Math. Phys.}, 402(2):1259--1306, 2023.
\newblock \href {https://doi.org/10.1007/s00220-023-04743-4}
  {\path{doi:10.1007/s00220-023-04743-4}}.

\bibitem{MedinaFlores2023directed}
Leonardo Medina-Espinosa and Gregorio~R. {Moreno Flores}.
\newblock Directed polymers in complex-valued random environments on the tree.
\newblock arXiv:2310.02209, 2023.
\newblock \href {https://doi.org/10.48550/arXiv.2310.02209}
  {\path{doi:10.48550/arXiv.2310.02209}}.

\bibitem{holomorphic_chaos_fourier_2024}
Joseph Najnudel, Elliot Paquette, and Nick Simm.
\newblock Secular coefficients and the holomorphic multiplicative chaos.
\newblock {\em Ann. Probab.}, 51(4):1193--1248, 2023.
\newblock \href {https://doi.org/10.1214/22-AOP1616}
  {\path{doi:10.1214/22-AOP1616}}.

\bibitem{NewmanWu2019}
Charles~M. Newman and Wei Wu.
\newblock {L}ee--{Y}ang property and {G}aussian multiplicative chaos.
\newblock {\em Commun. Math. Phys.}, 369(1):153--170, 2019.
\newblock \href {https://doi.org/10.1007/s00220-019-03453-0}
  {\path{doi:10.1007/s00220-019-03453-0}}.

\bibitem{yang_lee_experimental_2024}
Xinhua Peng, Hui Zhou, Bo-Bo Wei, Jiangyu Cui, Jiangfeng Du, and Ren-Bao Liu.
\newblock Experimental observation of {L}ee--{Y}ang zeros.
\newblock {\em Phys. Rev. Lett.}, 114(1):010601, 2015.
\newblock \href {https://doi.org/10.1103/PhysRevLett.114.010601}
  {\path{doi:10.1103/PhysRevLett.114.010601}}.

\bibitem{quantum_interference_2019}
Efim~B. Rozenbaum, Leonid~A. Bunimovich, and Victor Galitski.
\newblock Early-time exponential instabilities in nonchaotic quantum systems.
\newblock {\em Phys. Rev. Lett.}, 125(1):014101, 2020.
\newblock \href {https://doi.org/10.1103/PhysRevLett.125.014101}
  {\path{doi:10.1103/PhysRevLett.125.014101}}.

\bibitem{Takahashi2011}
Kazutaka Takahashi.
\newblock Replica analysis of partition-function zeros in spin-glass models.
\newblock {\em J. Phys. A: Math. Theor.}, 44(23):235001, 2011.
\newblock \href {https://doi.org/10.1088/1751-8113/44/23/235001}
  {\path{doi:10.1088/1751-8113/44/23/235001}}.

\bibitem{lee_yang_formalism_2024}
Pascal~M. Vecsei, Jose~L. Lado, and Christian Flindt.
\newblock {L}ee--{Y}ang formalism for phase transitions of interacting fermions
  using tensor networks.
\newblock {\em Phys. Rev. B}, 111(7):075134, 2025.
\newblock \href {https://doi.org/10.1103/PhysRevB.111.075134}
  {\path{doi:10.1103/PhysRevB.111.075134}}.

\end{thebibliography}

\end{document}